\documentclass[11pt,a4paper]{article}

\usepackage[T1]{fontenc}
\usepackage{lmodern}
\usepackage{amsmath,amssymb,amsthm}
\usepackage{mathrsfs}
\usepackage{enumitem} 
\usepackage{bm}   
\usepackage{graphicx}
\usepackage{subcaption}
\usepackage[unicode,colorlinks=true,linkcolor=red,citecolor=red,urlcolor=magenta]{hyperref}
\usepackage[top=2.5cm,bottom=2.5cm,left=2cm,right=2cm]{geometry}
\usepackage[square,numbers,sort&compress]{natbib}
\usepackage{caption} 
\usepackage{xcolor}
\title{Optimal Dirichlet Boundary Control for 2D Stochastic \\Navier--Stokes Flows}

\author{Nguyen Duc Phuong$^{1}$\footnote{Corresponding author: \texttt{nguyenducphuong@iuh.edu.vn} (Nguyen Duc Phuong).}, Erkan Nane$^{2}$, Suleyman Ulusoy$^{3}$\\[2mm]
\small $^{1}$Faculty of Fundamental Science, Industrial University of Ho Chi Minh City, Ho Chi Minh City, Vietnam\\
\small $^{2}$Department of Mathematics and Statistics, Auburn University, Auburn, AL, 36849, USA\\
\small $^{3}$Department of Mathematics and Physics, Faculty of Arts and Sciences,\\
\small  American University of Ras Al Khaimah, United Arab Emirates\\
}

\date{October 2026} 

\theoremstyle{plain}
\newtheorem{theorem}{Theorem}[section]
\newtheorem{proposition}[theorem]{Proposition}
\newtheorem{lemma}[theorem]{Lemma}
\newtheorem{corollary}[theorem]{Corollary} 

\theoremstyle{definition}
\newtheorem{definition}[theorem]{Definition}

\newtheorem{remark}[theorem]{Remark}

\numberwithin{equation}{section}

\begin{document}
\maketitle

\begin{abstract}
We study an optimal Dirichlet boundary control problem for the two dimensional stochastic incompressible Navier--Stokes equations on a bounded domain. The control prescribes the boundary velocity and the dynamics are driven by multiplicative noise. A solenoidal Stokes lifting gives a homogeneous variational formulation, energy bounds and weighted stability estimates. For a quadratic velocity tracking cost, we prove existence of an optimal control on a nonempty compact convex admissible class with box and flux constraints. Under an additional decay condition on the diffusion and bounded data path norms, we establish exponential integrability, the linearized stochastic Oseen equation and one-sided G\^{a}teaux differentiability of the control to state map. A backward adjoint problem yields a variational duality identity and first-order necessary conditions. Under an additional exponential moment condition we prove strong adjoint regularity and represent the boundary derivative by the negative adjoint traction. We obtain a projection onto the full admissible set; reduction to pointwise box formulas requires a flux multiplier and additional feasibility.


\end{abstract}

\section{Introduction}\label{sec:intro}

Boundary actuation is one of the most natural mechanisms to influence incompressible flows in bounded domains, since in many applications the available actuators are located on the wall. In this work we study an optimal control problem for a two-dimensional stochastic incompressible flow, where the control enters through Dirichlet boundary data for the velocity field and the dynamics are perturbed by a multiplicative noise. Our objective is to derive a complete first-order optimality system, in the spirit of boundary control frameworks developed for the stochastic Navier--Stokes equations.

\medskip
Deterministic optimal boundary control for the Navier--Stokes system has a long history and a rich analytical theory; early contributions include the pioneering work of Abergel and Temam \cite{AbergelTemam1990} and the systematic analysis of Dirichlet boundary control problems by Fursikov, Gunzburger and Hou \cite{FursikovGunzburgerHou1998}, among many others. For optimality systems and second-order analysis in Navier--Stokes control we refer, for instance, to Tr\"oltzsch and Wachsmuth \cite{TroltzschWachsmuth2006}. On the stochastic side, well-posedness and qualitative properties of stochastic Navier--Stokes equations are by now classical; see, e.g., Mikulevicius and Rozovskii \cite{MikuleviciusRozovskii2004} and related works. The presence of randomness on or through the boundary introduces additional difficulties, already visible for parabolic models with Dirichlet boundary noise \cite{AlosBonaccorsi2002,BrzezniakGoldysPeszatRusso2015}, and more recently in fluid dynamical settings with stochastic boundary conditions \cite{AgrestiLuongo2024}.

In stochastic boundary control problems, a full set of tools---stability results, linearization, an adjoint backward equation, duality arguments, and first-order optimality conditions---has been developed in recent works. For related developments on stochastic PDEs with fractional operators in time and space, see \cite{MijenaNane2015SpaceTimeFracSPDE}; stochastic fluid models with fractional memory and delay are considered in \cite{TuanPhuongThach2023}. Related maximum-principle approaches for stochastic control in nonstandard time-changed dynamics were developed in \cite{NaneNi2021TimeChangedControl}. In particular, Chemetov and Cipriano studied stochastic 2D Navier--Stokes flows with Navier-type boundary laws \cite{ChemetovCipriano2024JOTA,ChemetovCipriano2025}, and related boundary control questions for the unsteady stochastic Stokes system can be found in \cite{BennerTrautwein2020}. In this paper we follow the same general approach, but we focus on a different and practically relevant type of boundary, namely Dirichlet boundary control, where the velocity is prescribed on the controlled part of the boundary. This setting is common in applications, for instance, prescribing inflow or outflow profiles or enforcing a given wall velocity. Mathematically, moving from Navier-type boundary laws to Dirichlet control changes the main functional framework and the way the control enters the equations; as a result, the expression of the boundary derivative also changes. 

\medskip
Let $\mathcal O\subset\mathbb R^2$ be a bounded $C^2$-domain with boundary $\Gamma$ and let $(\Omega,\mathscr F,(\mathscr F_t)_{t\in[0,T]},\mathbb P)$ be a filtered probability space carrying a cylindrical Wiener process $W$. We consider the stochastic Navier--Stokes system
\begin{equation}\label{eq:SNSE-intro}
\left\{
\begin{aligned}
dy +\bigl[(y\cdot\nabla)y-\nu\Delta y+\nabla\pi\bigr]\,dt &= f\,dt + G(t,y)\,dW_t
&&\text{in }(0,T)\times\mathcal O,\\
\nabla\cdot y&=0 &&\text{in }(0,T)\times\mathcal O,\\
y&=g &&\text{on }(0,T)\times\Gamma,\\
y(0)&=y_0 &&\text{in }\mathcal O,
\end{aligned}
\right.
\end{equation}
where $g$ is the boundary control, $\nu>0$ is the viscosity, and $G$ is defined on the full velocity space $L^2(\mathcal O)^2$ and satisfies Lipschitz and linear growth assumptions. Additional decay, differentiability and moment assumptions are imposed explicitly for the sensitivity and traction results. Incompressibility requires the usual compatibility condition on the normal trace of $g$. A key analytical difficulty is the non-homogeneous Dirichlet boundary condition in \eqref{eq:SNSE-intro}: to work in the classical solenoidal spaces with homogeneous boundary data, we introduce a suitable Dirichlet lifting and reduce \eqref{eq:SNSE-intro} to a stochastic Navier--Stokes equation with homogeneous boundary condition and additional lower order terms. This reduction is crucial both for well-posedness and for the sensitivity/adjoint analysis.

\medskip
Given a desired velocity field $y_d$, we minimize a quadratic tracking functional of the form
\begin{equation}\label{eq:cost-intro}
J(g):=\mathbb E\Bigl[
\frac12\int_0^T \|y(t;g)-y_d(t)\|_{L^2(\mathcal O)}^2\,dt
+\frac{\lambda}{2}\int_0^T \|g(t)\|_{L^2(\Gamma)}^2\,dt
\Bigr],
\end{equation}
over a nonempty compact convex admissible class $U_{\rm ad}$ of progressively measurable boundary controls, with fixed initial boundary value and uniformly bounded boundary path norms. The precise compactness and compatibility assumptions are given in Section~\ref{sec:functional}.
The introductory notation uses a common weight $\lambda$; Section~\ref{sec:functional} allows separate positive weights for the normal and tangential components. Here $y(\cdot;g)$ denotes the unique solution of \eqref{eq:SNSE-intro} corresponding to $g$.

\medskip
We develop a Dirichlet boundary control framework under explicit control-compactness and integrability hypotheses. First, we establish well-posedness of the lifted state equation and weighted stability estimates. Compactness of the admissible control class then gives existence of an optimal control by the direct method. Under an additional state-dependent decay condition on the noise, we prove exponential energy estimates and unweighted Lipschitz continuity. We use these estimates to establish the linearized equation and one-sided G\^{a}teaux differentiability of the control to state map. Finally, a backward adjoint problem yields a variational duality identity and first-order necessary conditions. An additional exponential moment condition, with a sufficient restriction on the noise intensity, gives an adjoint pressure and traction representation. The corresponding projection is onto the full admissible set; pointwise box formulas additionally require a zero-flux multiplier and feasibility in the chosen control class.

The main mathematical difficulties arise from the interplay between Dirichlet boundary control, the incompressibility constraint, and multiplicative noise. Since the control is imposed through nonhomogeneous velocity traces, the state does not belong to the standard solenoidal space with homogeneous boundary conditions; thus, one must introduce a solenoidal Dirichlet lifting and derive robust energy estimates for the homogeneous component in the presence of additional terms involving the lifting and its time derivative. Moreover, the nonlinear convection combined with the multiplicative stochastic perturbation complicates stability and sensitivity analysis, so that uniform higher integrability estimates are needed to justify linearization, the backward adjoint equation, and the duality argument yielding a traction-based boundary gradient and optimality system.

This paper is organized as follows: Section~\ref{sec:functional} introduces the functional setting, the admissible controls and the Dirichlet lifting. Section~\ref{sec:lipschitz} proves weighted stability and states the additional integrability needed for unweighted Lipschitz continuity. Section~\ref{sec:existence} establishes the existence of optimal controls. Section~\ref{sec:expint} derives exponential integrability estimates. Sections~\ref{sec:linearized}--\ref{sec:gateaux} analyze the linearized equation and the G\^{a}teaux differentiability of the control to state map. Section~\ref{sec:adjoint} introduces the adjoint backward equation, while Section~\ref{sec:duality} proves the key duality identity. Finally, Section~\ref{sec:optimality} states and proves the first-order optimality conditions.

\section{Functional Setting and control problem}\label{sec:functional}

Let $\mathcal O\subset\mathbb R^2$ be a bounded connected domain with $C^2$ boundary
$\Gamma$, and fix $T>0$. We use a complete probability space carrying a cylindrical
Wiener process $W$ on a separable Hilbert space $\mathsf U$. The filtration is the
usual augmentation of that generated by $W$ and an independent initial sigma-field
$\mathscr F_0$. In particular, square-integrable martingales have the representation
property with respect to $W$, with an $\mathscr F_0$-measurable initial value.
This property is needed for the backward equation in Section~\ref{sec:adjoint}.
All processes below have progressively measurable versions. We write
$L^r_{\mathcal P}(\Omega;L^s(0,T;X))$ for the corresponding Bochner spaces, and use
$L^r_{\mathcal P}(\Omega;C([0,T];X))$ for adapted continuous processes with the
indicated moment of the supremum norm.

Set $E:=L^2(\mathcal O;\mathbb R^2)$, with inner product $(\cdot,\cdot)$ and norm
$\|\cdot\|$, and define
\[
\mathcal V:=\{v\in C_c^\infty(\mathcal O;\mathbb R^2):\operatorname{div}v=0\},
\qquad H:=\overline{\mathcal V}^{\,E},\qquad
V:=\overline{\mathcal V}^{\,H_0^1(\mathcal O)^2}.
\]
Thus, $H$ consists of solenoidal $L^2$ fields with zero normal trace, whereas $V$
has zero full boundary trace. We identify $H$ with its dual in
$V\hookrightarrow H\hookrightarrow V'$, and put $\|v\|_V=\|\nabla v\|_{L^2}$.
The state with nonzero Dirichlet data generally belongs to $E$ and $H^1(\mathcal O)^2$,
not to $H$ and $V$. Only its homogeneous component belongs to the latter spaces.

The Leray--Helmholtz projector $\mathbb P_H:E\to H$ is defined by
\[
(\mathbb P_H v,\varphi)=(v,\varphi)\quad(\varphi\in H),\qquad
v-\mathbb P_Hv\in H^\perp.
\]
The Stokes operator and its variational extension are
\begin{equation}\label{eq:Stokes-def}
Av=-\mathbb P_H\Delta v,\quad D(A)=H^2(\mathcal O)^2\cap V,
\qquad \langle Av,\varphi\rangle=(\nabla v,\nabla\varphi)\quad(v,\varphi\in V).
\end{equation}
In particular $(Av,v)=\|v\|_V^2$. There are eigenfunctions $e_k\in D(A)$,
orthonormal in $H$ and complete in $V$, with $0<\mu_k\uparrow\infty$, satisfying
\begin{equation}\label{eq:Stokes-eigen}
\left\{\begin{aligned}
-\Delta e_k+\nabla r_k&=\mu_ke_k &&\text{in }\mathcal O,\\
\operatorname{div}e_k&=0 &&\text{in }\mathcal O,\\
e_k&=0 &&\text{on }\Gamma.
\end{aligned}\right.
\qquad
P_Nv:=\sum_{k=1}^N(v,e_k)e_k,\quad V_N:=\operatorname{span}\{e_1,\ldots,e_N\}.
\end{equation}
Here $\mu_k>0$ is the $k$-th Stokes eigenvalue,
$e_k$ is the associated velocity eigenfunction, and
$r_k\in H^1(\mathcal O)$ is the associated pressure.
Since only $\nabla r_k$ enters the eigenvalue problem,
we fix the additive constant by requiring
\[
\int_{\mathcal O} r_k\,dx=0.
\]
Applying the Leray--Helmholtz projector eliminates
the pressure gradient and gives $Ae_k=\mu_k e_k$.
For $F\in V'$, $P_NF$ means $\sum_{k\le N}\langle F,e_k\rangle e_k$;
for a Hilbert--Schmidt operator, $P_N$ acts on its range.

We use the trilinear form
\begin{equation}\label{eq:b-def}
b(u,v,w):=\int_{\mathcal O}(u\cdot\nabla)v\cdot w\,dx,
\qquad u,v,w\in H^1(\mathcal O)^2.
\end{equation}
It is trilinear, and is unrelated to the scalar tangential control also denoted by $b$.
If $u$ is solenoidal and at least one of $v,w$ has zero trace, integration by parts gives
$b(u,v,w)=-b(u,w,v)$. In particular $b(u,v,v)=0$ for $v\in V$, even when
$u\cdot n$ is nonzero on $\Gamma$.

For clarity, we collect the analytical and stochastic estimates used in the proofs.
For the spatial inequalities below, see
\cite{Ladyzhenskaya1969,Temam2001,AdamsFournier2003,Galdi2011}.
\begin{align}
\|v\|&\le C_P\|v\|_V &&(v\in V),\label{eq:poincare}\\
\|v\|_{L^4}&\le C_L\|v\|^{1/2}\|v\|_V^{1/2} &&(v\in V),\label{eq:lady}\\
\|v\|_{L^4}&\le C\|v\|^{1/2}\|v\|_{H^1}^{1/2} &&(v\in H^1(\mathcal O)^2),\label{eq:lady-full}\\
|b(u,v,w)|&\le C\|u\|^{1/2}\|u\|_V^{1/2}\|v\|_V
                 \|w\|^{1/2}\|w\|_V^{1/2} &&(u,v,w\in V),\label{eq:b-est}\\
|b(u,v,w)|&\le\|u\|_{L^4}\|v\|_{L^4}\|w\|_V
 &&(\operatorname{div}u=0,\ w\in V),\label{eq:b-dual}\\
\|v\|_{H^2}&\le C\|Av\|,\qquad
\|\nabla v\|_{L^4}\le C\|v\|_V^{1/2}\|Av\|^{1/2}
 &&(v\in D(A)).\label{eq:Stokes-interp}
\end{align}
Here \eqref{eq:poincare} is the Poincar\'e inequality, and \eqref{eq:lady} is the two-dimensional Ladyzhenskaya inequality. Estimate \eqref{eq:lady-full} is the
Gagliardo--Nirenberg interpolation inequality written with the full $H^1$ norm.
The trilinear estimate \eqref{eq:b-est} follows from H\"older's and Ladyzhenskaya's inequalities, whereas \eqref{eq:b-dual} follows from integration by parts
and H\"older's inequality. The first inequality in \eqref{eq:Stokes-interp}
is the Stokes elliptic regularity estimate. The second follows by applying the
Gagliardo--Nirenberg interpolation inequality to $\nabla v$ and then using Stokes regularity. Also $W^{1,p}(\mathcal O)\hookrightarrow L^\infty(\mathcal O)$ for $p>2$, $H^{1/2}(\mathcal O)\hookrightarrow L^4(\mathcal O)$, and the trace map
$H^s(\mathcal O)\to H^{s-1/2}(\Gamma)$ is bounded for the values $s=1,2$ used here.
The time trace theorem gives
\begin{equation}\label{eq:time-trace}
H^1(0,T;E)\cap L^2(0,T;H^1(\mathcal O)^2)
\hookrightarrow C([0,T];H^{1/2}(\mathcal O)^2)
\hookrightarrow C([0,T];L^4(\mathcal O)^2).
\end{equation}
See \cite{LionsMagenes1972,McLean2000} for interpolation, time traces and spatial traces.
H\"older's inequality is used with reciprocal exponents summing to one. The versions
of Young's inequality needed below are
\begin{equation}\label{eq:Young}
xy\le\frac{x^r}{r}+\frac{y^{r'}}{r'},\quad
xy\le\varepsilon x^r+C_{r,\varepsilon}y^{r'},\qquad
r>1,\quad r'=\frac r{r-1},\quad x,y\ge0.
\end{equation}
We use $r=2$ and $r=4/3$ or $4$ as appropriate; the power must agree with the
quantity to be absorbed. Gr\"onwall's lemma, in the form
\begin{equation}\label{eq:Gronwall}
X(t)\le a+\int_0^t k(s)X(s)\,ds
\quad\Longrightarrow\quad X(t)\le a\exp\!\left(\int_0^t k(s)\,ds\right)
\end{equation}
for nonnegative $X,k$ and $a\ge0$, is applied pathwise or after a deterministic
bound has been obtained for the coefficient. Integrability of a random $k$ alone
does not permit replacing $\mathbb E[kX]$ by a deterministic multiple of $\mathbb EX$.

If $(f_j)$ is an orthonormal basis of $\mathsf U$, write formally
$W_t=\sum_{j\ge1}W_t^j f_j$, where  $(W_t^j)_{t\in[0,T]}$, $j\ge1$ are independent standard Brownian motions.
The series need not converge in $\mathsf U$. For $Q\in\mathcal L_2(\mathsf U;H)$,
\begin{equation}\label{eq:cyl-W}
\int_0^t Q\,dW:=\sum_{j\ge1}\int_0^t Qf_j\,dW^j,
\qquad
\mathbb E\left\|\int_0^t Q\,dW\right\|^2
=\mathbb E\int_0^t\|Q\|_{\mathcal L_2}^2\,ds.
\end{equation}
The series converges in $L^2(\Omega;H)$ when the right side is finite.
For a continuous real-valued local martingale $M$ starting at zero,
the  Burkholder--Davis--Gundy (BDG) inequality gives
\begin{equation}\label{eq:BDG}
\mathbb E\sup_{0\le s\le t}|M_s|^r
\le C_r\mathbb E\langle M\rangle_t^{r/2},
\qquad 1\le r<\infty,
\end{equation}
where $\langle M\rangle$ denotes the quadratic variation of $M$
and $C_r>0$ depends only on $r$.
The estimate is used whenever the right-hand side is finite,
with localization otherwise. Doob's inequality
for a nonnegative submartingale $Z$ is
$\mathbb E\sup_{s\le T}Z_s^r\le(r/(r-1))^r\mathbb EZ_T^r$ for $r>1$.
The process $\exp(\theta M_t-\theta^2\langle M\rangle_t/2)$ is a nonnegative
local martingale, hence a supermartingale. Novikov's sufficient condition for it
to be a true martingale is $\mathbb E\exp(\theta^2\langle M\rangle_T/2)<\infty$.
These facts and their stopped versions are used in Section~\ref{sec:expint}; see
\cite{RevuzYor1999,KaratzasShreve1991,DaPratoZabczyk2014}.

We will also use the variational It\^{o} formula. If
$dX=F\,dt+Q\,dW$ in $V'$, with $X\in L^2(0,T;V)\cap C([0,T];H)$,
$F\in L^2(0,T;V')$ and $Q\in L^2(0,T;\mathcal L_2(\mathsf U;H))$ locally,
then
\begin{equation}\label{eq:Ito-variational}
d\|X\|^2=2\langle F,X\rangle\,dt+\|Q\|_{\mathcal L_2}^2\,dt+2(X,Q\,dW).
\end{equation}
For two such processes $X,Y$, polarization gives
\begin{equation}\label{eq:Ito-product}
d(X,Y)=\langle F_X,Y\rangle\,dt+\langle F_Y,X\rangle\,dt
 +(Q_X,Q_Y)_{\mathcal L_2}\,dt+(X,Q_Y\,dW)+(Y,Q_X\,dW).
\end{equation}
One proves these identities by applying the scalar It\^{o} formula to the coefficients
of $P_NX$, summing over $k\le N$, and passing to the limit after stopping all energy
and quadratic-variation terms. In particular the trace term is
$\sum_j\|Qf_j\|^2$; no derivative of $X$ in $H$ is being assumed.
References for this variational justification are
\cite{PrevotRockner2007,DaPratoZabczyk2014}. The scalar quadratic covariation in
\eqref{eq:Ito-product} is the sum of coordinate covariations, namely
$[X,Y]^{\mathrm{tr}}_t=\int_0^t(Q_X,Q_Y)_{\mathcal L_2}\,ds$.

Let
$G:[0,T]\times E\to\mathcal L_2(\mathsf U;H)$ be measurable and suppose that
\begin{align}
\|G(t,y_1)-G(t,y_2)\|_{\mathcal L_2}&\le K\|y_1-y_2\|,\label{eq:G-lip}\\
\|G(t,y)\|_{\mathcal L_2}&\le K(1+\|y\|).\label{eq:G-growth}
\end{align}
The domain is $E$, because $G(t,y)$ must be defined for nonzero normal boundary data.
Its range is still solenoidal with zero normal trace. Additional assumptions for
exponential integrability and differentiation will be stated explicitly in
Sections~\ref{sec:expint} and~\ref{sec:linearized}.

Let $n,\tau$ be the outward unit normal and a consistently oriented unit tangent
on $\Gamma$. We parametrize the Dirichlet control as $g=a n+b\tau$, with
\begin{equation}\label{eq:flux}
\int_\Gamma a(t)\,d\gamma=0\quad\text{for a.e. }(\omega,t).
\end{equation}
Fix $p>2$ and define the boundary spaces
\[
H_p(\Gamma)=W^{1-1/p,p}(\Gamma),\qquad
\mathcal H_p(\Gamma)=L^2(0,T;H_p(\Gamma))\cap
H^1(0,T;H^{-1/2}(\Gamma)),
\]
where the equivalent graph norm uses only the $L^2H_p$ norm and the
$L^2H^{-1/2}$ norm of the time derivative. Put
$X_\Gamma:=\mathcal H_p(\Gamma)^2$ and
$\mathcal U:=L^4_{\mathcal P}(\Omega;X_\Gamma)$.

\begin{lemma}[Solenoidal Dirichlet lifting]\label{lem:lifting}
On the closed subspace of boundary pairs satisfying \eqref{eq:flux}, there is a
bounded linear Stokes lifting $\alpha=\mathcal D(a,b)$ satisfying
\begin{equation}\label{eq:Stokes-lifting}
-\Delta\alpha+\nabla r_\alpha=0,\quad\operatorname{div}\alpha=0
\quad\text{in }\mathcal O,\qquad \alpha|_\Gamma=a n+b\tau.
\end{equation}
It has the bounds
\begin{align}
&\|\alpha\|_{W^{1,p}}\le C(\|a\|_{H_p}+\|b\|_{H_p}),\label{eq:lifting-est}\\
&\|\mathcal D(a,b)\|_E\le C(\|a\|_{H^{-1/2}}+\|b\|_{H^{-1/2}}),\label{eq:lift-negative}\\
&\|\alpha\|_{H^1(0,T;E)}+\|\alpha\|_{L^2(0,T;W^{1,p})}
+\|\alpha\|_{C([0,T];L^4)}\le C\|(a,b)\|_{X_\Gamma}.\label{eq:lift-time}
\end{align}
The second estimate refers to the extension by transposition. In particular,
\[
\partial_t\alpha=\mathcal D(\partial_ta,\partial_tb)\in L^2(0,T;E).
\]
For every $\varphi\in V$,
\begin{equation}\label{eq:lift-harmonic}
(\nabla\alpha,\nabla\varphi)=0.
\end{equation}
\end{lemma}

\begin{proof}
The Dirichlet Stokes problem with the zero total flux condition has a unique
velocity extension with \eqref{eq:lifting-est}; see
\cite{FursikovGunzburgerHou1998,Raymond2006,Galdi2011}.
For completeness, if $F\in E$, solve
$-\Delta v+\nabla r=F$, $\operatorname{div}v=0$, $v|_\Gamma=0$, with
$\int_{\mathcal O}r=0$. Stokes regularity gives
$\|v\|_{H^2}+\|r\|_{H^1}\le C\|F\|$.
Green's formula defines the extension by
\[
(\mathcal D(a,b),F)=-\langle a n+b\tau,\partial_n v-rn\rangle_\Gamma.
\]
The boundary traction lies in $H^{1/2}(\Gamma)^2$, proving
\eqref{eq:lift-negative}. This definition agrees with the classical lifting for
smooth data, hence with \eqref{eq:Stokes-lifting} by density.
Linearity and the weak time derivative give the first two terms of
\eqref{eq:lift-time}; \eqref{eq:time-trace} gives the third.
Testing \eqref{eq:Stokes-lifting} against $\varphi\in V$ gives
\eqref{eq:lift-harmonic}. The flux restriction applies to the domain of $\mathcal D$;
a solenoidal extension does not exist for arbitrary nonzero-flux boundary pairs.
\end{proof}

Write
\begin{equation}\label{eq:y-u-alpha}
y=u+\alpha,\qquad \alpha=\mathcal D(a,b).
\end{equation}
All admissible control pairs have a common initial value $g_0=(a_0,b_0)$ in
$H^{-1/2}(\Gamma)^2$. The initial state $y_0$ is an $E$-valued solenoidal
$\mathscr F_0$-measurable variable, and
$u_0:=y_0-\mathcal Dg_0\in L^\infty(\Omega;H)$.
We assume $f\in L^\infty_{\mathcal P}(\Omega;L^2(0,T;V'))$.
These deterministic bounds on the path norms are used for uniform energy and
exponential estimates; mere second moments would not give the latter.
The controlled equation is
\begin{equation}\label{eq:state}
\left\{\begin{aligned}
dy+\big[(y\cdot\nabla)y-\nu\Delta y+\nabla\pi\big]\,dt
 &=f\,dt+G(t,y)\,dW_t &&\text{in }(0,T)\times\mathcal O,\\
\operatorname{div}y&=0 &&\text{in }(0,T)\times\mathcal O,\\
y&=a n+b\tau &&\text{on }(0,T)\times\Gamma,\\
y(0)&=y_0 &&\text{in }\mathcal O.
\end{aligned}\right.
\end{equation}
The velocity formulation below is the precise meaning of this system when
$f\in V'$; a pressure is not required in its definition.

\begin{definition}[Strong variational solution]\label{def:strong-solution}
A strong variational solution of \eqref{eq:state} is $y=u+\alpha$ with
\[
u\in L^2_{\mathcal P}(\Omega;C([0,T];H))\cap
L^2_{\mathcal P}(\Omega;L^2(0,T;V)),
\]
such that for every $\varphi\in V$, almost surely for all $t\in[0,T]$,
\begin{align}
(u(t),\varphi)&+\nu\int_0^t(\nabla u,\nabla\varphi)\,ds
+\int_0^t\{b(u,u,\varphi)+b(u,\alpha,\varphi)+b(\alpha,u,\varphi)\}\,ds
\nonumber\\
&=(u_0,\varphi)+\int_0^t\{\langle f,\varphi\rangle
-(\partial_s\alpha,\varphi)-b(\alpha,\alpha,\varphi)\}\,ds
+\int_0^t(G(s,u+\alpha)\,dW_s,\varphi).
\label{eq:u-variational}
\end{align}
Here $b$ is defined in \eqref{eq:b-def}. The term
$\nu(\nabla\alpha,\nabla\varphi)$ vanishes specifically because of
\eqref{eq:lift-harmonic}; it could not be omitted for a general lifting.
The word ``strong'' refers to the prescribed stochastic basis and Wiener process.
\end{definition}

Let $\Gamma_c\subseteq\Gamma$ have positive boundary measure. Controls are
extended by zero on $\Gamma\setminus\Gamma_c$, with the zero extension belonging
to the stated boundary spaces. Choose a compact convex subset
$\mathcal K\subset\mathcal U$ (compact for the norm of $\mathcal U$), whose elements
obey $\|(a,b)(\omega)\|_{X_\Gamma}\le R$ almost surely, for a fixed $R<\infty$.
Define
\begin{equation}\label{eq:Uad}
\begin{split}
U_{\rm ad}:=\{(a,b)\in\mathcal K;\quad&a_{\min}\le a\le a_{\max},\quad
b_{\min}\le b\le b_{\max}\text{ on }\Gamma_c;\\
&a=b=0\text{ on }\Gamma\setminus\Gamma_c;\quad
\eqref{eq:flux}\text{ holds};\quad (a(0),b(0))=g_0\}.
\end{split}
\end{equation}
We assume $U_{\rm ad}\ne\varnothing$. It is convex and compact in $\mathcal U$.
Pointwise box bounds alone imply neither boundedness in $X_\Gamma$ nor compactness
in $\mathcal U$. One concrete choice for $\mathcal K$ is a compact convex set of
finite linear combinations of fixed bounded progressively measurable boundary
profiles in $X_\Gamma$, with coefficients in a compact subset of $\mathbb R^m$.
The profiles may be random. Compactness here is an assumption on the control
class, not a consequence of spatial compactness on $\mathcal O$.

\begin{theorem}[Well-posedness of the state]\label{thm:state-wp}
Under the assumptions of this section, each $(a,b)\in U_{\rm ad}$ has a unique
strong variational solution. If
\[
\mathcal E(v):=\sup_{t\le T}\|v(t)\|^2+
\int_0^T\|v(t)\|_{H^1}^2\,dt,
\]
then for every finite $m\ge1$,
\begin{equation}\label{eq:state-moments}
\sup_{(a,b)\in U_{\rm ad}}\mathbb E[\mathcal E(y)^m]<\infty.
\end{equation}
The same assertions hold on any class with the same deterministic control and
data bounds, without a compactness assumption.
\end{theorem}

\begin{proof}
The lifting estimate gives deterministic bounds for
$\|\alpha\|_{L^2H^1}$, $\|\partial_t\alpha\|_{L^2E}$ and
$\|\alpha\|_{CL^4}$. In the $N$-dimensional version of
\eqref{eq:u-variational}, use \eqref{eq:Ito-variational} and the cancellations
$b(u^N,u^N,u^N)=b(\alpha,u^N,u^N)=0$. The remaining terms satisfy
\[
2|b(u^N,\alpha,u^N)|\le\frac\nu4\|u^N\|_V^2
+C_\nu\|\alpha\|_{H^1}^2\|u^N\|^2,
\]
\[
2|b(\alpha,\alpha,u^N)|+2|\langle f-\partial_t\alpha,u^N\rangle|
\le\frac\nu2\|u^N\|_V^2
+C_\nu(\|\alpha\|_{L^4}^4+\|f\|_{V'}^2+\|\partial_t\alpha\|^2).
\]
The growth bound for $G$ therefore yields
\begin{equation}\label{eq:state-energy}
d\|u^N\|^2+\nu\|u^N\|_V^2\,dt
\le a(t)\|u^N\|^2\,dt+d(t)\,dt
+2(u^N,P_NG(t,u^N+\alpha)\,dW),
\end{equation}
where $a=C(1+\|\alpha\|_{H^1}^2)$ and
$d=C(1+\|f\|_{V'}^2+\|\partial_t\alpha\|^2+\|\alpha\|_{L^4}^4)$ have
deterministically bounded integrals. Multiplication by
$\exp(-\int_0^t a)$ removes the random drift coefficient. The BDG and Young
inequalities give the second moment estimate, first stopped and then by Fatous's lemma.
Applying It\^{o}'s formula to $(1+\|u^N\|^2)^m$, or iterating its integer versions,
gives uniformly in $N$
\[
\mathbb E\left[\sup_{t\le T}\|u^N(t)\|^{2m}
+\left(\int_0^T\|u^N\|_V^2\,dt\right)^m\right]\le C_m.
\]
The lower-order coefficients from the lifting have the same bounded integral;
the stochastic trace and BDG terms have at most the same polynomial order.

We specify how existence is obtained on the given stochastic basis.
With $F_t(v)$ denoting the drift of the lifted equation and
$Q_t(v)=G(t,v+\alpha)$, for $v_1,v_2\in V$, $d_v=v_1-v_2$, one has
\begin{align*}
2\langle F_t(v_1)-F_t(v_2),d_v\rangle+
\|Q_t(v_1)-Q_t(v_2)\|_{\mathcal L_2}^2
\le-\nu\|d_v\|_V^2+
C(1+\|v_2\|_V^2+\|\alpha\|_{H^1}^2)\|d_v\|^2.
\end{align*}
The drift is hemicontinuous. Its convection part satisfies
$\|B(v+\alpha,v+\alpha)\|_{V'}\le\|v+\alpha\|_{L^4}^2$ by
\eqref{eq:b-dual}, which is square-integrable in time by the energy bounds.
These are the coercivity, growth and local monotonicity estimates for the
variational Galerkin construction; see \cite{LiuRockner2010,PrevotRockner2007}.
One first stops the integrals of the displayed random coefficients, extracts
weak limits of the drift and diffusion, and uses the local monotonicity inequality
with a comparison process $v$ and its integrating factor. Substitution
$v=u-\varepsilon\varphi$ and hemicontinuity identify the drift as $F(u)$;
the nonnegative diffusion-difference term identifies $Q(u)$.
The variational It\^{o} theorem then supplies a continuous $H$-valued version and
\eqref{eq:u-variational}. This argument uses weak convergence of the stochastic
integrals as bounded linear maps on $L^2$, but not compactness in $\omega$.
The uniform estimates remove the stopping and pass to the limit by lower
semicontinuity. Applying the same integrating factor to the difference of two
solutions gives uniqueness. Finally \eqref{eq:lift-time} transfers the estimates
from $u$ to $y$, proving \eqref{eq:state-moments}.
\end{proof}

For $y_d\in L^4_{\mathcal P}(\Omega;L^2(0,T;E))$ and $\lambda_1,\lambda_2>0$, define
\begin{equation}\label{eq:cost}
J(a,b):=\mathbb E\left[\frac12\int_0^T\|y(t;a,b)-y_d(t)\|^2\,dt
+\frac{\lambda_1}{2}\int_0^T\|a(t)\|_{L^2(\Gamma)}^2\,dt
+\frac{\lambda_2}{2}\int_0^T\|b(t)\|_{L^2(\Gamma)}^2\,dt\right].
\end{equation}
The first term measures the mean-square mismatch between the velocity and the
prescribed target; this is the meaning of velocity tracking. The other terms
penalize the size of the boundary actuation. The fourth moment of
$\|y_d\|_{L^2(0,T;E)}$ is used for the adjoint estimates; its second moment suffices
for existence of a minimizer.

\begin{definition}[Optimal control]\label{def:optimal-control}
An element $(\bar a,\bar b)\in U_{\rm ad}$ is optimal if
\begin{equation}\label{eq:OCP}
J(\bar a,\bar b)=\inf_{(a,b)\in U_{\rm ad}}J(a,b).
\end{equation}
\end{definition}

\section{Lipschitz continuity of solutions}\label{sec:lipschitz}

This section establishes stability of the state with respect to Dirichlet boundary
controls. Let $(a_i,b_i)\in U_{\rm ad}$, $\alpha_i=\mathcal D(a_i,b_i)$,
$y_i=y(\cdot;a_i,b_i)$ and $u_i=y_i-\alpha_i$, $i=1,2$. Set
\[
\delta a=a_1-a_2,\quad\delta b=b_1-b_2,\quad
\delta\alpha=\alpha_1-\alpha_2,\quad\delta y=y_1-y_2,\quad
\delta u=u_1-u_2.
\]
Both the initial state and the initial boundary value are fixed, so
$\delta y(0)=\delta\alpha(0)=\delta u(0)=0$. The inequalities used below are
collected in Section~\ref{sec:functional}.

\begin{proposition}\label{prop:diff-eq}
For every $\varphi\in V$, almost surely for all $t\in[0,T]$,
\begin{align}
(\delta u(t),\varphi)&+\nu\int_0^t(\nabla\delta u,\nabla\varphi)\,ds
+\int_0^t\{b(\delta y,y_1,\varphi)+b(y_2,\delta y,\varphi)\}\,ds
\nonumber\\
&=-\int_0^t(\partial_s\delta\alpha,\varphi)\,ds
+\int_0^t((G(s,y_1)-G(s,y_2))\,dW_s,\varphi).
\label{eq:diff-var}
\end{align}
\end{proposition}

\begin{proof}
Subtract \eqref{eq:u-variational} for the two controls. Move
$b(\alpha_1,\alpha_1,\varphi)-b(\alpha_2,\alpha_2,\varphi)$ to the left
with a plus sign. The resulting sum is
\[
b(y_1,y_1,\varphi)-b(y_2,y_2,\varphi)
=b(\delta y,y_1,\varphi)+b(y_2,\delta y,\varphi).
\]
The lifting viscosity term is zero by \eqref{eq:lift-harmonic}, and the common
forcing and initial value cancel. This gives \eqref{eq:diff-var}.
\end{proof}

The pathwise control distance is
\begin{equation}\label{eq:control-distance}
\begin{split}
D_\delta^2:=\|(\delta a,\delta b)\|_{\mathcal U_T}^2
:={}&\|\delta a\|_{L^2H_p}^2+\|\partial_t\delta a\|_{L^2H^{-1/2}}^2\\
&+\|\delta b\|_{L^2H_p}^2+\|\partial_t\delta b\|_{L^2H^{-1/2}}^2.
\end{split}
\end{equation}
This is the squared $X_\Gamma$ norm and is a random variable, whereas
$\|(\delta a,\delta b)\|_{\mathcal U}=(\mathbb ED_\delta^4)^{1/4}$.
Define
\begin{equation}\label{eq:stability-weight}
Q_{12}=1+\|y_1\|_{H^1}^2+\|y_2\|_{H^1}^2,\qquad
R_{12}(t)=c_*\int_0^t Q_{12}(s)\,ds,\qquad \rho_{12}=e^{-R_{12}},
\end{equation}
where $c_*>0$ is a sufficiently large constant depending only on
$\nu,K,\mathcal O$. For a positive weight $\rho$, put
\[
Z_\rho(v):=\sup_{t\le T}\rho(t)\|v(t)\|^2+
\nu\int_0^T\rho(t)\|v(t)\|_V^2\,dt\quad(v\text{ with zero trace}).
\]

\begin{theorem}[Stability and Lipschitz continuity]\label{thm:lipschitz}
Under the assumptions of Section~\ref{sec:functional}, for $m=1,2,4$,
\begin{equation}\label{eq:weighted-stability}
\mathbb E[Z_{\rho_{12}}(\delta u)^m]\le C_m\mathbb ED_\delta^{2m},
\end{equation}
whenever the right side is finite. The control to state map is continuous from
$U_{\rm ad}$ with its $\mathcal U$ norm to
\[
\mathcal Y_2:=L^2_{\mathcal P}(\Omega;C([0,T];E))\cap
L^2_{\mathcal P}(\Omega;L^2(0,T;H^1(\mathcal O)^2)).
\]
If additionally
\begin{equation}\label{eq:EI-stability}
\sup_{g\in U_{\rm ad}}\mathbb E\exp\left(c\int_0^T\|y(t;g)\|_{H^1}^2\,dt\right)<\infty
\quad\text{for every finite }c>0,
\end{equation}
then, for $r=1,2$,
\begin{equation}\label{eq:lipschitz-y}
\mathbb E[\mathcal E(\delta y)^r]
\le C_r(\mathbb ED_\delta^{4r})^{1/2}.
\end{equation}
In particular, $S:U_{\rm ad}\subset\mathcal U\to\mathcal Y_2$ is Lipschitz.
Condition \eqref{eq:EI-stability} is established under additional noise hypotheses
in Section~\ref{sec:expint}; it does not follow from linear growth alone.
\end{theorem}

\begin{proof}
\emph{Step 1: The It\^{o} identity.}
Put $\delta G=G(t,y_1)-G(t,y_2)$. The coordinate formula
\[
d\sum_{k\le N}(\delta u,e_k)^2
=2\sum_{k\le N}(\delta u,e_k)\,d(\delta u,e_k)
+\sum_{k\le N}d[(\delta u,e_k)]
\]
has quadratic term $\|P_N\delta G\|_{\mathcal L_2}^2\,dt$.
After stopping the state energies, \eqref{eq:b-dual} makes the drift
$L^2(0,T;V')$ and \eqref{eq:G-lip} makes the diffusion square-integrable.
Passing to the limit as in \eqref{eq:Ito-variational} gives
\begin{align}
d\|\delta u\|^2+2\nu\|\delta u\|_V^2\,dt
={}&-2b(\delta y,y_1,\delta u)\,dt-2b(y_2,\delta y,\delta u)\,dt
-2(\partial_t\delta\alpha,\delta u)\,dt\nonumber\\
&+\|\delta G\|_{\mathcal L_2}^2\,dt+2(\delta u,\delta G\,dW).
\label{eq:ito-du-proof}
\end{align}
This justifies the energy identity without treating a random time-dependent
test function as a deterministic test in \eqref{eq:diff-var}.

\emph{Step 2: Convection and lifting terms.}
The cancellation $b(y_2,\delta u,\delta u)=0$ leaves
$b(\delta u,y_1,\delta u)$, $b(\delta\alpha,y_1,\delta u)$ and
$b(y_2,\delta\alpha,\delta u)$. By \eqref{eq:lady} and \eqref{eq:Young},
\[
2|b(\delta u,y_1,\delta u)|
\le\frac\nu4\|\delta u\|_V^2+C_\nu\|y_1\|_{H^1}^2\|\delta u\|^2.
\]
For both terms containing the lifting difference, transfer the derivative to
$\delta u$ using \eqref{eq:b-dual}. Thus,
\begin{align}
2|b(\delta\alpha,y_1,\delta u)|+2|b(y_2,\delta\alpha,\delta u)|
&\le\frac\nu4\|\delta u\|_V^2
+C_\nu(\|y_1\|_{L^4}^2+\|y_2\|_{L^4}^2)\|\delta\alpha\|_{L^4}^2,
\label{eq:bound-y2alpha}
\end{align}
and
\[
2|(\partial_t\delta\alpha,\delta u)|\le\frac\nu4\|\delta u\|_V^2
+C_\nu\|\partial_t\delta\alpha\|^2,\qquad
\|\delta G\|_{\mathcal L_2}^2\le2K^2(\|\delta u\|^2+\|\delta\alpha\|^2).
\]
Consequently,
\begin{equation}\label{eq:gronwall-prep}
d\|\delta u\|^2+\nu\|\delta u\|_V^2\,dt
\le c_*Q_{12}\|\delta u\|^2\,dt+\Xi_\delta\,dt
+2(\delta u,\delta G\,dW),
\end{equation}
where, increasing constants if necessary,
$\Xi_\delta\le C(\|\partial_t\delta\alpha\|^2+
Q_{12}\|\delta\alpha\|_{L^4}^2)$.

\emph{Step 3: Weighted estimates.}
Multiply by $\rho_{12}$. Since
$\rho_{12}'=-c_*Q_{12}\rho_{12}$ and
$\int_0^T\rho_{12}Q_{12}\,dt\le c_*^{-1}$, the lifting estimate
\eqref{eq:lift-time} implies the pathwise bound
\begin{equation}\label{eq:weighted-forcing}
\int_0^T\rho_{12}\Xi_\delta\,dt\le C D_\delta^2.
\end{equation}
For $X=\rho_{12}\|\delta u\|^2$, the martingale has quadratic variation bounded by
\[
C\int_0^T X(t)^2\,dt+
C\sup_{t\le T}X(t)\int_0^T\rho_{12}\|\delta\alpha\|^2\,dt.
\]
BDG with exponents $m=1,2,4$, followed by Young's inequality, absorbs a fixed
fraction of $\mathbb E\sup X^m$. The first term also leaves
$C_m\int_0^T\mathbb E\sup_{s\le t}X(s)^m\,dt$, to which deterministic
Gr\"onwall applies. Together with \eqref{eq:weighted-forcing} this proves
\eqref{eq:weighted-stability}, including the weighted dissipation term.
All estimates are first stopped; their constants do not depend on the stopping
level, so Fatou removes localization.

\emph{Step 4: Continuity without an exponential hypothesis.}
Suppose $g_n\to g$ in $\mathcal U$ within $U_{\rm ad}$. Then
$\mathbb EZ_{\rho_{n}}(u_n-u)\to0$. The state estimate
\eqref{eq:state-moments} bounds $\mathbb ER_n(T)$ uniformly, and
\[
Z_1(u_n-u)\le e^{R_n(T)}Z_{\rho_n}(u_n-u).
\]
For fixed $L$, first restrict to $\{R_n(T)\le L\}$, and then let $L\to\infty$.
Markov's inequality shows that $Z_1(u_n-u)\to0$ in probability.
The second moments of these energies are uniformly bounded by
\eqref{eq:state-moments}, so they are uniformly integrable. Their expectations
therefore converge to zero. Finally \eqref{eq:lift-time} gives convergence of
$\alpha_n-\alpha$ in the required norms. This proves continuity of $S$.

\emph{Step 5: Unweighted Lipschitz estimates.}
Under \eqref{eq:EI-stability}, H\"older's inequality gives, for $r=1,2$,
\begin{align*}
\mathbb E Z_1(\delta u)^r
&\le(\mathbb Ee^{2rR_{12}(T)})^{1/2}
       (\mathbb E Z_{\rho_{12}}(\delta u)^{2r})^{1/2}\\
&\le C_r(\mathbb ED_\delta^{4r})^{1/2}.
\end{align*}
The lifting contributes at most $CD_\delta^2$ to $\mathcal E(\delta y)$.
Poincar\'e's inequality for $\delta u$, followed by \eqref{eq:lift-time}, proves
\eqref{eq:lipschitz-y}. In particular it is the $L^4(\Omega;X_\Gamma)$ control
norm, not the $L^2(\Omega;X_\Gamma)$ norm, which appears in the $L^2$ state estimate.
\end{proof}

\begin{remark}\label{rem:lipschitz}
The weighted estimate is valid under Lipschitz and linear growth assumptions on
$G$. Removing the weight requires control of its reciprocal, as made explicit
above. This distinction is essential in the stochastic setting.
\end{remark}

\section{Existence of an Optimal Control}\label{sec:existence}

We prove existence on the compact admissible class specified in \eqref{eq:Uad}.
The compactness is in the norm of $\mathcal U$, including the probability variable.
The proof therefore does not require a compact embedding of a Bochner space over
$\Omega$.

\begin{lemma}[Well-definedness and lower semicontinuity of $J$]\label{lem:J-lsc}
Under the assumptions of Section~\ref{sec:functional}, $J$ is finite, nonnegative
and continuous on $U_{\rm ad}$ in the $\mathcal U$ topology. The expected quadratic
control penalties are weakly lower semicontinuous in $\mathcal U$.
\end{lemma}

\begin{proof}
The state estimate \eqref{eq:state-moments} and the assumed second moment of
$\|y_d\|_{L^2E}$ make the tracking term finite. The bounded inclusion
$X_\Gamma\hookrightarrow L^2(0,T;L^2(\Gamma)^2)$ makes the control terms finite.
Every term is nonnegative.

If $g_n\to g$ in $\mathcal U$ within $U_{\rm ad}$, Theorem~\ref{thm:lipschitz}
gives $S(g_n)\to S(g)$ in $L^2(\Omega\times(0,T);E)$. The inequality
\[
\big|\|v-y_d\|_{L^2(\Omega\times(0,T);E)}^2-
       \|w-y_d\|_{L^2(\Omega\times(0,T);E)}^2\big|
\le\|v-w\|_{L^2}\big(\|v-y_d\|_{L^2}+\|w-y_d\|_{L^2}\big)
\]
proves convergence of the tracking term, and the same argument proves convergence
of the control penalties. Their weak lower semicontinuity follows from convexity
and continuity of the squared norm composed with the bounded linear inclusion
into $L^2(\Omega\times(0,T)\times\Gamma)$; see \cite{Brezis2011}.
No weak lower semicontinuity of the nonlinear reduced tracking term on arbitrary
bounded subsets of $\mathcal U$ is asserted.
\end{proof}

\begin{theorem}[Existence of an optimal control]\label{thm:existence}
Under the assumptions of Section~\ref{sec:functional}, the problem \eqref{eq:OCP}
has an optimal control $(\bar a,\bar b)\in U_{\rm ad}$.
\end{theorem}

\begin{proof}
Choose a minimizing sequence $g_n=(a_n,b_n)$ in the nonempty set $U_{\rm ad}$.
Compactness supplies a subsequence converging strongly in $\mathcal U$ to
$\bar g\in\mathcal K$. The box constraints and zero extension pass to the limit
in $L^2(\Omega\times(0,T)\times\Gamma)$. The total flux is a continuous linear
functional of the boundary data. Evaluation at $t=0$ is continuous into
$H^{-1/2}(\Gamma)^2$ by the definition of $X_\Gamma$. Hence
$\bar g\in U_{\rm ad}$. Theorem~\ref{thm:lipschitz} identifies the state limit as
$S(\bar g)$, and Lemma~\ref{lem:J-lsc} gives
\[
J(\bar g)=\lim_{n\to\infty}J(g_n)=\inf_{g\in U_{\rm ad}}J(g).
\]
\end{proof}


Spatial and temporal compactness alone does not ensure strong
compactness for random controls. To see this, fix $t_0\in(0,T)$
and let $(r_n)$ be independent $\mathscr F_{t_0}$-measurable
random variables satisfying
$\mathbb P(r_n=1)=\mathbb P(r_n=-1)=1/2$.
Choose nonzero functions
$\psi\in C_c^\infty((t_0,T))$ and
$\varphi\in C_c^\infty(\mathcal O;\mathbb R^2)$, and set
$ 
v_n(\omega,t,x)=r_n(\omega)\psi(t)\varphi(x).
 $
These processes are adapted, and their spatial and temporal
Sobolev norms are bounded independently of $n$ and $\omega$.
However, independence and $\mathbb E r_n=0$ imply that,
for $n\ne m$,
\[
\begin{aligned}
\|v_n-v_m\|_{L^2(\Omega\times(0,T)\times\mathcal O;\mathbb R^2)}^2
&=\mathbb E|r_n-r_m|^2
  \|\psi\|_{L^2(0,T)}^2
  \|\varphi\|_{L^2(\mathcal O)}^2\\
&=2\|\psi\|_{L^2(0,T)}^2
  \|\varphi\|_{L^2(\mathcal O)}^2>0.
\end{aligned}
\]
Thus $(v_n)$ has no strongly convergent subsequence in this space.
This example explains why we impose compactness on the admissible
control class: the Aubin--Lions compactness lemma
\cite{Aubin1963}, applied only in space and time, does not
provide strong compactness in the probability variable.

\section{Exponential integrability}\label{sec:expint}

Exponential integrability requires an assumption stronger than
\eqref{eq:G-growth}. In this section, and in the sensitivity analysis below, we assume
\begin{equation}\label{eq:G-decay}
\|G(t,y)\|_{\mathcal L_2(\mathsf U;H)}^2\le\frac{L}{1+\|y\|^2},
\qquad t\in[0,T],\quad y\in E,
\end{equation}
for some $L>0$. This still allows state-dependent multiplicative noise.
It is analogous to an additional diffusion hypothesis used in
\cite{ChemetovCipriano2025}; none of the Navier-slip state theorems is being
applied to the Dirichlet problem.

Let $R_\alpha$ be a deterministic constant such that, uniformly over $U_{\rm ad}$,
\begin{equation}\label{eq:alpha-uniform}
\|\alpha\|_{L^2H^1}+\|\partial_t\alpha\|_{L^2E}
+\|\alpha\|_{CE}+\|\alpha\|_{CL^4}\le R_\alpha\quad\text{a.s.}
\end{equation}
Such a constant exists by \eqref{eq:lift-time}. The energy calculation of
Theorem~\ref{thm:state-wp}, now using \eqref{eq:G-decay}, gives
\begin{equation}\label{eq:ito-energy-u}
d\|u\|^2+\nu\|u\|_V^2\,dt
\le a_\alpha(t)\|u\|^2\,dt+d_\alpha(t)\,dt
+2(u,G(t,u+\alpha)\,dW),
\end{equation}
where we may take
\begin{align}
a_\alpha&=C_\nu\|\alpha\|_{H^1}^2,\nonumber\\
d_\alpha&=C_\nu(\|f\|_{V'}^2+\|\partial_t\alpha\|^2+\|\alpha\|_{L^4}^4)+L.
\label{eq:Lambda}
\end{align}
Fix deterministic bounds
\[
\int_0^T a_\alpha\,dt\le A_0,\qquad
\|u_0\|^2+\int_0^T d_\alpha\,dt\le B_0,
\]
which follow from the data bounds and \eqref{eq:alpha-uniform}. Define
\begin{equation}\label{eq:xi}
\xi(t)=\exp\left(-\int_0^t a_\alpha(s)\,ds\right),\qquad e^{-A_0}\le\xi\le1.
\end{equation}
The product rule yields
\begin{equation}\label{eq:weighted-energy}
\begin{gathered}
X(t)+\nu\int_0^tY(s)\,ds\le B_0+M_t,
\qquad X=\xi\|u\|^2,\quad Y=\xi\|u\|_V^2,\\
M_t=2\int_0^t\xi(s)(u(s),G(s,u(s)+\alpha(s))\,dW_s).
\end{gathered}
\end{equation}
In the stochastic integral the coefficients are evaluated at the integration
time. Its quadratic variation satisfies
\begin{align}
\langle M\rangle_T
&=4\int_0^T\xi^2\|G(t,y)^*u\|_{\mathsf U}^2\,dt\nonumber\\
&\le4L\int_0^T\frac{\|y-\alpha\|^2}{1+\|y\|^2}\,dt
\le8LT(1+R_\alpha^2)=:V_0.
\label{eq:quadvar}
\end{align}
In particular this is a deterministic quadratic-variation bound.

\begin{theorem}[Exponential integrability]\label{thm:exp-int}
Under \eqref{eq:G-decay} and the standing data and control bounds, let
\[
S_\xi:=\sup_{t\le T}\xi(t)\|u(t)\|^2+
\nu\int_0^T\xi(t)\|u(t)\|_V^2\,dt.
\]
For every $\eta>0$ the moment $\mathbb Ee^{\eta S_\xi}$ is uniformly finite.
More precisely, for $0<\eta<(16V_0)^{-1}$,
\begin{equation}\label{eq:exp-int-est}
\mathbb E\exp(\eta S_\xi^2)
\le\frac{\exp(8\eta B_0^2)}{1-16\eta V_0}.
\end{equation}
Consequently, \eqref{eq:EI-stability} holds. There are deterministic constants
$c_0,c_1,c_2,c_3>0$ such that
\begin{equation}\label{eq:state-exponents}
I_1:=\int_0^T\|y\|_{H^1}^2\,dt\le c_0+c_1S_\xi,\qquad
I_2:=\int_0^T\|y\|_{L^4}^4\,dt\le c_3+c_2S_\xi^2.
\end{equation}
In particular $\sup_{g\in U_{\rm ad}}\mathbb Ee^{cI_2}<\infty$ whenever
$c c_2<(16V_0)^{-1}$.
\end{theorem}

\begin{proof}
By \eqref{eq:quadvar}, Novikov's condition holds for every fixed real $\theta$,
since $\mathbb E\exp(\theta^2\langle M\rangle_T/2)\le e^{\theta^2V_0/2}$.
The exponential martingale maximal estimate therefore gives, for $r>0$,
\[
\mathbb P\left(\sup_{t\le T}M_t\ge r\right)
\le\inf_{\theta>0}\exp(-\theta r+\theta^2V_0/2)
=\exp(-r^2/(2V_0)).
\]
This can alternatively be proved with stopped nonnegative supermartingales,
without asserting any independence between an exponential martingale and its
quadratic variation. Set $U=\sup_{t\le T}M_t\ge0$. Since both $X$ and $Y$ are
nonnegative, \eqref{eq:weighted-energy} implies separately
$\sup X\le B_0+U$ and $\nu\int Y\le B_0+U$. Thus,
\begin{equation}\label{eq:S-le-A+supM}
S_\xi\le2B_0+2U.
\end{equation}
The factor $2$ is needed when combining a supremum and a terminal dissipation
integral. The Gaussian tail of $U$ implies $\mathbb Ee^{cU}<\infty$ for every
$c>0$. Moreover $S_\xi^2\le8B_0^2+8U^2$, and the tail integral identity gives
\begin{align*}
\mathbb Ee^{8\eta U^2}
&=1+8\eta\int_0^\infty e^{8\eta s}\mathbb P(U^2>s)\,ds\\
&\le1+8\eta\int_0^\infty
e^{-(1/(2V_0)-8\eta)s}\,ds
=\frac1{1-16\eta V_0}.
\end{align*}
This proves \eqref{eq:exp-int-est}. All calculations are first made on stopped
solutions; the deterministic bound \eqref{eq:quadvar} and Fatou's lemma remove
the stopping without changing the constants.

For the last assertions, use $y=u+\alpha$, \eqref{eq:poincare},
\eqref{eq:lady}, and $\xi\ge e^{-A_0}$:
\[
I_1\le2R_\alpha^2+
\frac{2(1+C_P^2)e^{A_0}}\nu S_\xi,
\]
\[
I_2\le8TR_\alpha^4+
\frac{8C_L^4e^{2A_0}}\nu S_\xi^2.
\]
These specify admissible choices of $c_0,c_1,c_2,c_3$ and finish the proof.
\end{proof}

\begin{remark}\label{rem:exp-int}
The decay assumption \eqref{eq:G-decay} controls the quadratic variation of the
energy martingale uniformly. With only linear growth, a term quadratic in the
energy remains and cannot be absorbed into a linear term by choosing a small
exponential parameter. Even the scalar equation $dX=X\,dW$, $X(0)=1$, has
$X_t=e^{W_t-t/2}$ and $\mathbb Ee^{\eta X_t^2}=\infty$ for every $t,\eta>0$.
Thus, the additional hypothesis is substantive. A concrete admissible diffusion
is $G(t,y)=\sqrt L(1+\|y\|^2)^{-1/2}Q(t)$, where
$\|Q(t)\|_{\mathcal L_2}\le1$; it is state-dependent and has bounded Lipschitz
Fr\'echet derivative.
\end{remark}

\section{Linearized state equation}\label{sec:linearized}

We analyze the linear equation \eqref{eq:lin-formal} obtained by differentiating
\eqref{eq:state}. The strategy is related to the Navier boundary analysis in
\cite{ChemetovCipriano2024JOTA,ChemetovCipriano2025}, but all boundary liftings and
estimates here concern Dirichlet data. Throughout this section assume
\eqref{eq:G-decay}, as well as the standing hypotheses of Section~\ref{sec:functional}.

Fix a reference control $(\bar a,\bar b)\in U_{\rm ad}$, meaning a control at
which the equation is linearized, and write
$\bar\alpha=\mathcal D(\bar a,\bar b)$, $\bar y=S(\bar a,\bar b)$,
$\bar u=\bar y-\bar\alpha$. Let $\mathcal U_0$ be the closed subspace of
$\mathcal U$ consisting of perturbations with zero total normal flux, zero
extension outside $\Gamma_c$ and zero initial boundary value. For
$h=(\delta a,\delta b)\in\mathcal U_0$, put $\beta=\mathcal D h$; then
\begin{equation}\label{eq:lin-bc}
\beta|_\Gamma=\delta a n+\delta b\tau=:h_\Gamma,
\qquad \operatorname{div}\beta=0,\qquad\beta(0)=0.
\end{equation}

Assume that $G(t,\cdot):E\to\mathcal L_2(\mathsf U;H)$ is Fr\'echet
differentiable, with derivative satisfying
\begin{align}
\|DG(t,y)\|_{\mathcal L(E;\mathcal L_2(\mathsf U;H))}&\le K,\label{eq:DG-bound}\\
\|DG(t,y_1)-DG(t,y_2)\|_{\mathcal L(E;\mathcal L_2(\mathsf U;H))}
&\le K\|y_1-y_2\|.\label{eq:DG-lip}
\end{align}
Specifically, Fr\'echet differentiability means
\[
\lim_{\|v\|\to0}\frac{\|G(t,y+v)-G(t,y)-DG(t,y)v\|_{\mathcal L_2}}{\|v\|}=0.
\]
It implies the directional, or G\^{a}teaux, limit with the same bounded linear
derivative. We use the stronger $C^{1,1}$ assumptions above to estimate the
nonlinear remainder; mere existence of directional derivatives would not suffice.
The Banach-space fundamental theorem of calculus gives
\begin{equation}\label{eq:Banach-Taylor}
\begin{aligned}
&G(t,y+v)-G(t,y)
=\int_0^1DG(t,y+\theta v)v\,d\theta,\\
&\|G(t,y+v)-G(t,y)-DG(t,y)v\|_{\mathcal L_2}
\le\frac K2\|v\|^2.
\end{aligned}
\end{equation}
see \cite{Deimling1985}. Set $C_t=DG(t,\bar y(t))$.

The solution $z$ of the linearized equation is specified by
\begin{equation}\label{eq:lin-formal}
\left\{\begin{aligned}
dz+\big[-\nu\Delta z+(\bar y\cdot\nabla)z+(z\cdot\nabla)\bar y
+\nabla\pi_z\big]\,dt&=C_tz\,dW_t
&&\text{in }(0,T)\times\mathcal O,\\
\operatorname{div}z&=0 &&\text{in }(0,T)\times\mathcal O,\\
z&=h_\Gamma &&\text{on }(0,T)\times\Gamma,\\
z(0)&=z_0 &&\text{in }\mathcal O.
\end{aligned}\right.
\end{equation}
The reference field $\bar y$ is a fixed coefficient, not an additional unknown.
Each term is linear in $z$. The two convection terms are the derivative of
$(y\cdot\nabla)y$ at $\bar y$. For boundary control differentiation the initial
state is fixed, so $z_0=0$.

Write
\begin{equation}\label{eq:z-w-beta}
z=w+\beta,
\end{equation}
where $w$ has zero boundary trace. Define $F_\beta\in V'$ through its action:
\begin{equation}\label{eq:Fbeta}
\langle F_\beta,\varphi\rangle
=-(\partial_t\beta,\varphi)-\nu(\nabla\beta,\nabla\varphi)
-b(\bar y,\beta,\varphi)-b(\beta,\bar y,\varphi),\qquad\varphi\in V.
\end{equation}
Here $\langle\cdot,\cdot\rangle$ denotes the $V',V$ dual pairing. The viscosity
term equals zero by \eqref{eq:lift-harmonic}, but retaining it in the displayed
action is useful for the duality calculation. The expression $A\beta$ is not
used: $\beta$ generally does not belong to $D(A)$ or even to $H$.

\begin{definition}[Strong variational solution of the linearized equation]\label{def:lin-sol}
A solution is $z=w+\beta$ with
$w\in L^2_{\mathcal P}(\Omega;C([0,T];H))\cap
L^2_{\mathcal P}(\Omega;L^2(0,T;V))$ such that, for every $\varphi\in V$,
almost surely for all $t\in[0,T]$,
\begin{align}
(w(t),\varphi)&+\nu\int_0^t(\nabla w,\nabla\varphi)\,ds
+\int_0^t\{b(\bar y,w,\varphi)+b(w,\bar y,\varphi)\}\,ds\nonumber\\
&=(z_0,\varphi)+\int_0^t\langle F_\beta,\varphi\rangle\,ds
+\int_0^t(C_s(w+\beta)\,dW_s,\varphi).
\label{eq:lin-var}
\end{align}
The initial value is $w(0)=z_0$, since $\beta(0)=0$.
\end{definition}

\begin{theorem}[Well-posedness of the linearized equation]\label{thm:lin-wp}
Assume \eqref{eq:G-decay} and \eqref{eq:DG-bound}--\eqref{eq:DG-lip}.
For every $h\in\mathcal U_0$ and $z_0\in L^4(\Omega,\mathscr F_0;H)$ there is a
unique solution of \eqref{eq:lin-formal} in the sense of Definition~\ref{def:lin-sol}.
It depends linearly on $(h,z_0)$ and, for $r=1,2$,
\begin{equation}\label{eq:lin-est}
\mathbb E[\mathcal E(z)^r]
\le C_r\left(\mathbb E(\|z_0\|^2+\|h\|_{X_\Gamma}^2)^{2r}\right)^{1/2},
\end{equation}
provided the right side is finite. In particular the case $r=2$ requires eighth
moments of the data; these hold for differences of the bounded admissible
controls with $z_0=0$.
\end{theorem}

\begin{proof}
\emph{Step 1: Galerkin construction.}
Use the Dirichlet Stokes eigenproblem and projection in
\eqref{eq:Stokes-eigen}. Seek $w^N=\sum_{k\le N}\gamma_k^Ne_k$ satisfying
\begin{align}
(w^N(t),\varphi)&+\nu\int_0^t(\nabla w^N,\nabla\varphi)\,ds
+\int_0^t\{b(\bar y,w^N,\varphi)+b(w^N,\bar y,\varphi)\}\,ds\nonumber\\
&=(P_Nz_0,\varphi)+\int_0^t\langle F_\beta,\varphi\rangle\,ds
+\int_0^t(P_NC_s(w^N+\beta)\,dW_s,\varphi),\qquad\varphi\in V_N.
\label{eq:galerkin}
\end{align}
In coordinates its diffusion coefficients are
$(C_t(w^N+\beta)f_j,e_k)$, $k\le N$, $j\ge1$. Thus, the state vector has
$N$ coordinates, while the noise may have countably many coordinates. The rows
are square-summable by the Hilbert--Schmidt bound, so this is an
$\mathbb R^N$-valued SDE driven by cylindrical noise in the precise sense of
\eqref{eq:cyl-W}. The two bases $(e_k)$ and $(f_j)$ need not coincide.
The usual Picard construction for Hilbert-space stochastic integrals applies
after truncating the progressively measurable drift coefficients; see
\cite{DaPratoZabczyk2014,PrevotRockner2007}. The estimates below allow removal of
these truncations on $[0,T]$.

\emph{Step 2: The It\^{o} estimate.}
Apply the scalar formula to $\sum_{k\le N}|\gamma_k^N|^2$, with the
quadratic correction $\sum_{k\le N,j\ge1}|(C_t(w^N+\beta)f_j,e_k)|^2$.
This yields exactly
\begin{align}
d\|w^N\|^2+2\nu\|w^N\|_V^2\,dt
={}&2\langle F_\beta,w^N\rangle\,dt-2b(w^N,\bar y,w^N)\,dt\nonumber\\
&+\|P_NC_t(w^N+\beta)\|_{\mathcal L_2}^2\,dt
+2(w^N,P_NC_t(w^N+\beta)\,dW).
\label{eq:ito-wN}
\end{align}
The other convection term is zero because $w^N$ has zero trace.
The projection must be retained in this identity; it can be dropped in an
upper bound because $P_N$ is a contraction.
As in the stability proof,
\[
2|b(w^N,\bar y,w^N)|\le\frac\nu4\|w^N\|_V^2
+C_\nu\|\bar y\|_{H^1}^2\|w^N\|^2,
\]
and
\begin{equation}\label{eq:Fbeta-bound}
\|F_\beta\|_{V'}^2\le
C\big(\|\partial_t\beta\|^2+
\|\bar y\|_{L^4}^2\|\beta\|_{L^4}^2\big).
\end{equation}
The viscosity term vanishes by the Stokes lifting. Let
$R_{\bar y}(t)=c_*\int_0^t(1+\|\bar y\|_{H^1}^2)\,ds$ and
$\rho_{\bar y}=e^{-R_{\bar y}}$. Increasing $c_*$ if necessary, the
weighted forcing integral is bounded pathwise by $C\|h\|_{X_\Gamma}^2$,
using \eqref{eq:lift-time} and
$\int_0^T\rho_{\bar y}(1+\|\bar y\|_{H^1}^2)\,dt\le c_*^{-1}$.
Exactly the BDG argument following \eqref{eq:weighted-forcing} gives
\begin{equation}\label{eq:wN-est-final}
\mathbb E Z_{\rho_{\bar y}}(w^N)^m
\le C_m\mathbb E(\|z_0\|^2+\|h\|_{X_\Gamma}^2)^m,
\qquad m=1,2,4.
\end{equation}
Theorem~\ref{thm:exp-int} controls all exponential moments of $R_{\bar y}(T)$.
H\"older's inequality, with $m=2r$, removes the weight and proves
\eqref{eq:lin-est} at the approximation level.

\emph{Step 3: Passage to the limit.}
The bounds give weakly convergent subsequences in $L^2(\Omega\times(0,T);V)$
and in the corresponding diffusion space. To pass terms containing $\bar y$,
first truncate it on $\{\|\bar y\|_{H^1}\le M\}$; multiplication is then a
bounded linear operation between the relevant spaces. For fixed $M$, weak
convergence suffices in every term. The stochastic integral is a bounded linear
map on the square-integrable integrand space, so it preserves weak convergence;
the It\^{o} isometry alone does not turn weak convergence into strong convergence.
Let $M\to\infty$ using the weighted estimates and localization of
$\int\|\bar y\|_{H^1}^2$. The limit satisfies \eqref{eq:lin-var}.
The variational It\^{o} theorem gives the continuous $H$-valued version, and lower
semicontinuity transfers the estimates. This also justifies removing the
coefficient truncations used in Step~1.

\emph{Step 4: Uniqueness and the boundary part.}
The difference of two solutions with the same data has $\beta=0$, $F_\beta=0$
and zero initial value. Its weighted estimate is zero, hence the difference
vanishes. Superposition proves linear dependence on the data. Finally
$z=w+\beta$, \eqref{eq:lift-time} and Poincar\'e's inequality yield
\eqref{eq:lin-est} for the full nonhomogeneous state $z$.
\end{proof}

\begin{remark}\label{rem:lin}
The derivative with respect to the boundary control uses $z_0=0$ and
$h(0)=0$. These are consequences of fixing $y_0$ and the common initial boundary
value. They also remove initial endpoint terms in the duality identity.
\end{remark}

\section{G\^{a}teaux differentiability of the control}\label{sec:gateaux}

The control to state map is $S:(a,b)\mapsto y(\cdot;a,b)$, where $y$ solves
\eqref{eq:state}. We prove differentiability along admissible directions by comparing
one-sided difference quotients with the solution of the linearized equation, as in
\cite{FursikovGunzburgerHou1998,ChemetovCipriano2025}.
Since $U_{\rm ad}$ is a constrained set, we distinguish one-sided
directional derivatives along admissible directions from two-sided
G\^{a}teaux derivatives on an open set.

Fix $(\bar a,\bar b)\in U_{\rm ad}$ and a perturbation
$h=(\delta a,\delta b)\in\mathcal U_0$ with
$\|h(\omega)\|_{X_\Gamma}$ essentially bounded. Suppose
$g^\varepsilon=(\bar a,\bar b)+\varepsilon h\in U_{\rm ad}$ for small
$\varepsilon>0$. In particular this applies to every
$h=(a-\bar a,b-\bar b)$ with $(a,b)\in U_{\rm ad}$.
Set
\[
\bar y=S(\bar a,\bar b),\qquad y^\varepsilon=S(g^\varepsilon),\qquad
z^\varepsilon=\frac{y^\varepsilon-\bar y}{\varepsilon},\qquad
\beta=\mathcal D h.
\]
Let $z$ be the solution of \eqref{eq:lin-formal} with $z_0=0$.
The lifting is linear, so
$\alpha^\varepsilon=\bar\alpha+\varepsilon\beta$. Consequently,
\begin{equation}\label{eq:zeps-decomp}
z^\varepsilon=\frac{u^\varepsilon-\bar u}{\varepsilon}+\beta,
\qquad z=w+\beta,
\qquad r^\varepsilon:=z^\varepsilon-z\text{ has zero boundary and initial data}.
\end{equation}

\begin{theorem}[One-sided G\^{a}teaux derivative]\label{thm:gateaux}
Under \eqref{eq:G-decay} and \eqref{eq:DG-bound}--\eqref{eq:DG-lip},
\begin{equation}\label{eq:rem-goal}
\frac{S((\bar a,\bar b)+\varepsilon h)-S(\bar a,\bar b)}{\varepsilon}
\longrightarrow z\quad\text{in }\mathcal Y_2\quad(\varepsilon\downarrow0)
\end{equation}
for every bounded admissible direction $h$ described above. The derivative is the
linear response $S'(\bar a,\bar b)h=z$. By \eqref{eq:lin-est}, this response is a
bounded linear map on $\mathcal U_0$ into $\mathcal Y_2$.
On the affine class of compatible controls with essentially bounded
$X_\Gamma$ path norms, without the box and $\mathcal K$ restrictions, the same
argument applies to both signs of $\varepsilon$ and gives the usual G\^{a}teaux
derivative in bounded directions.
\end{theorem}

\begin{proof}
\emph{Step 1: The exact remainder equation.}
Define $B(v,v)\in V'$ by
$\langle B(v,v),\varphi\rangle=b(v,v,\varphi)$ for solenoidal $v$.
The expansion $y^\varepsilon=\bar y+\varepsilon z^\varepsilon$ gives
\begin{equation}\label{eq:conv-expansion}
\begin{split}
\varepsilon^{-1}\big((y^\varepsilon\cdot\nabla)y^\varepsilon
-(\bar y\cdot\nabla)\bar y\big)
={}(\bar y\cdot\nabla)z^\varepsilon
+(z^\varepsilon\cdot\nabla)\bar y
 +\varepsilon(z^\varepsilon\cdot\nabla)z^\varepsilon.
\end{split}
\end{equation}
Thus, $r^\varepsilon$ satisfies
\begin{equation}\label{eq:rho-var}
dr^\varepsilon+[\nu Ar^\varepsilon+\mathcal B_{\bar y}r^\varepsilon]\,dt
=\mathcal R^\varepsilon\,dt+(C_tr^\varepsilon+\mathcal N^\varepsilon)\,dW,
\qquad r^\varepsilon(0)=0,
\end{equation}
where $\langle\mathcal B_{\bar y}v,\varphi\rangle
=b(\bar y,v,\varphi)+b(v,\bar y,\varphi)$ and
\begin{align}
\mathcal R^\varepsilon&=-\varepsilon B(z^\varepsilon,z^\varepsilon),\label{eq:R-eps}\\
\mathcal N^\varepsilon&=\frac{G(t,y^\varepsilon)-G(t,\bar y)}{\varepsilon}
-C_tz^\varepsilon.\label{eq:S-eps}
\end{align}
The factor $\varepsilon$ in \eqref{eq:R-eps} is essential.
The viscous and time-derivative lifting terms cancel exactly, so no boundary
remainder is left.

\emph{Step 2: Fourth moment bounds and small source terms.}
The $r=2$ case of \eqref{eq:lipschitz-y}, applied to
$g^\varepsilon-(\bar a,\bar b)=\varepsilon h$, and
\eqref{eq:lin-est} imply
\begin{equation}\label{eq:quotient-fourth}
\sup_{0<\varepsilon\le\varepsilon_0}\mathbb E\mathcal E(z^\varepsilon)^2
+\mathbb E\mathcal E(z)^2<\infty.
\end{equation}
These estimates use bounded path norms of $h$, which supply the required eighth
moments. By \eqref{eq:b-dual}, \eqref{eq:lady-full} and
\eqref{eq:Banach-Taylor},
\begin{align}
\|\mathcal R^\varepsilon\|_{V'}^2&\le
C\varepsilon^2\|z^\varepsilon\|^2\|z^\varepsilon\|_{H^1}^2,\label{eq:R-est}\\
\|\mathcal N^\varepsilon\|_{\mathcal L_2}^2&\le
C\varepsilon^2\|z^\varepsilon\|^4.\label{eq:S-est}
\end{align}
Hence,
\begin{equation}\label{eq:small-sources}
\mathbb E\int_0^T(\|\mathcal R^\varepsilon\|_{V'}^2+
\|\mathcal N^\varepsilon\|_{\mathcal L_2}^2)\,dt\le C\varepsilon^2.
\end{equation}
Uniform second moments alone would not imply these product bounds; the fourth
energy moment in \eqref{eq:quotient-fourth} is used explicitly.

\emph{Step 3: Localized convergence.}
It\^{o}'s formula in \eqref{eq:rho-var}, followed by Young and BDG, is the same
linear energy estimate as in Section~\ref{sec:linearized}. To avoid applying
deterministic Gr\"onwall to a random coefficient, set
\[
\tau_M=\inf\left\{t:c_*\int_0^t(1+\|\bar y(s)\|_{H^1}^2)\,ds\ge M\right\}\wedge T.
\]
The integrating factor is bounded below by $e^{-M}$ on $[0,\tau_M]$.
Using \eqref{eq:small-sources},
\begin{equation}\label{eq:rho-est}
\mathbb E\left[\sup_{t\le\tau_M}\|r^\varepsilon(t)\|^2+
\nu\int_0^{\tau_M}\|r^\varepsilon\|_V^2\,dt\right]\le C_M\varepsilon^2.
\end{equation}
The term $C\|\bar y\|_{H^1}^2\|r^\varepsilon\|^2$ is included in this
integrating factor; it has not been discarded.

\emph{Step 4: Remove localization.}
By \eqref{eq:quotient-fourth}, $Z_1(r^\varepsilon)$ has uniformly bounded
second moments. Since $\tau_M\uparrow T$ almost surely,
\begin{align*}
\mathbb EZ_1(r^\varepsilon)
&\le C_M\varepsilon^2+
\mathbb E\Big[Z_1(r^\varepsilon)\mathbf1_{\{\tau_M<T\}}\Big]\\
&\le C_M\varepsilon^2+C\mathbb P(\tau_M<T)^{1/2}.
\end{align*}
Let $\varepsilon\downarrow0$ and then $M\to\infty$. This proves
$\mathbb EZ_1(r^\varepsilon)\to0$ and, by Poincar\'e's inequality,
\eqref{eq:rem-goal}. It is precisely the definition of the directional
derivative in the indicated state space. Linearity and boundedness of the
response follow from Theorem~\ref{thm:lin-wp}.
\end{proof}

\begin{remark}\label{rem:gateaux}
The conclusion is $\|S(\bar g+\varepsilon h)-S(\bar g)-\varepsilon z\|_{\mathcal Y_2}
=o(\varepsilon)$. One-sided directional derivatives along admissible directions suffice to derive the necessary optimality condition on the convex set $U_{\rm ad}$; Fr\'echet differentiability of $S$ is not required.
\end{remark}

\section{Adjoint equation}\label{sec:adjoint}

We introduce the backward adjoint equation associated with the linearized equation and
the tracking cost. Throughout, the standing assumptions, \eqref{eq:G-decay},
and \eqref{eq:DG-bound}--\eqref{eq:DG-lip} hold.

\subsection{Backward adjoint equation }
Let $(\bar a,\bar b)\in U_{\rm ad}$ be an optimal control and
$\bar y=S(\bar a,\bar b)$. Put
$\ell=\bar y-y_d\in L^4_{\mathcal P}(\Omega;L^2(0,T;E))$.
The linearized convection operator and its variational adjoint are defined by
\begin{equation}\label{eq:Bstar-def}
\langle\mathcal B_{\bar y}z,p\rangle
=b(\bar y,z,p)+b(z,\bar y,p)
=\langle\mathcal B_{\bar y}^*p,z\rangle,\qquad z,p\in V.
\end{equation}
Writing $D(p)=\tfrac12(\nabla p+(\nabla p)^\top)$ and integrating by parts gives
\begin{equation}\label{eq:adj-convection-gauge}
\mathcal B_{\bar y}^*p=\mathbb P_H[-2D(p)\bar y]
\quad\text{in }V'.
\end{equation}
The unprojected expression
$-(\bar y\cdot\nabla)p+(\nabla\bar y)^\top p$ differs from
$-2D(p)\bar y$ by the gradient $\nabla(\bar y\cdot p)$.
Absorbing this gradient into the pressure is useful for the strong regularity
estimate, since it avoids differentiating $\bar y$ there.

Let $C_t=DG(t,\bar y(t)):E\to\mathcal L_2(\mathsf U;H)$. Its adjoint is
\begin{equation}\label{eq:Cstar}
C_t^*:\mathcal L_2(\mathsf U;H)\to E,\qquad
(C_tz,Q)_{\mathcal L_2}=(z,C_t^*Q)\quad(z\in E).
\end{equation}
Thus, the variational equation uses $\mathbb P_H\ell$ and
$\mathbb P_HC_t^*q$, whereas the unprojected equation uses the full $E$-valued
quantities. This distinction matters for the pressure and the normal boundary
gradient.

The adjoint has the following PDE form, understood distributionally until the
regularity in Proposition~\ref{prop:traction} is established:
\begin{equation}\label{eq:adj-strong}
\left\{\begin{aligned}
-dp+[-\nu\Delta p-2D(p)\bar y+\nabla\pi_p]\,dt
&=(\ell+C_t^*q)\,dt-q\,dW_t
&&\text{in }(0,T)\times\mathcal O,\\
\operatorname{div}p&=0 &&\text{in }(0,T)\times\mathcal O,\\
p&=0 &&\text{on }(0,T)\times\Gamma,\\
p(T)&=0 &&\text{in }\mathcal O.
\end{aligned}\right.
\end{equation}
Equivalently, the convection in the first line may be written
$-(\bar y\cdot\nabla)p+(\nabla\bar y)^\top p$ with pressure
$\widehat\pi_p=\pi_p-\bar y\cdot p$. The pressure convention in
\eqref{eq:adj-strong} will be used throughout the traction calculation.

\begin{definition}[Adjoint strong variational solution]\label{def:adjoint}
A solution of \eqref{eq:adj-strong} is a progressively measurable pair $(p,q)$ with
\[
p\in L^2_{\mathcal P}(\Omega;C([0,T];H))\cap
L^2_{\mathcal P}(\Omega;L^2(0,T;V)),\qquad
q\in L^2_{\mathcal P}(\Omega;L^2(0,T;\mathcal L_2(\mathsf U;H))),
\]
such that $p(T)=0$ and, for every $\varphi\in V$, almost surely for all $t$,
\begin{align}
(p(t),\varphi)&+\nu\int_t^T(\nabla p,\nabla\varphi)\,ds
+\int_t^T\langle\mathcal B_{\bar y}^*p,\varphi\rangle\,ds\nonumber\\
&=\int_t^T(\ell+C_s^*q,\varphi)\,ds
-\int_t^T(q\,dW_s,\varphi).
\label{eq:adj-var}
\end{align}
For uniqueness with random unbounded coefficients we use the weighted energy
class in \eqref{eq:adj-weighted} below; solutions constructed here belong to that
class. The weight is part of the solution class for the well-posedness assertion.
\end{definition}

\subsection{Existence, uniqueness and estimates}
Choose $k_1$ sufficiently large in terms of $\nu,K,\mathcal O$, and put
\[
R_1(t)=k_1\int_0^t(1+\|\bar y\|_{H^1}^2)\,ds.
\]
\begin{theorem}[Well-posedness of the adjoint equation]\label{thm:adj-wp}
There exists a unique adjoint pair in the weighted class satisfying
\begin{equation}\label{eq:adj-weighted}
\mathbb E\left[\sup_{t\le T}e^{R_1(t)}\|p(t)\|^2+
\int_0^T e^{R_1(t)}\big(\nu\|p\|_V^2+\|q\|_{\mathcal L_2}^2
+R_1'(t)\|p\|^2\big)\,dt\right]<\infty.
\end{equation}
Moreover
\begin{equation}\label{eq:adj-est}
\mathbb E\sup_{t\le T}\|p(t)\|^2+
\nu\mathbb E\int_0^T\|p\|_V^2\,dt+
\mathbb E\int_0^T\|q\|_{\mathcal L_2}^2\,dt
\le C\left(\mathbb E\left[\int_0^T\|\ell\|^2\,dt\right]^2\right)^{1/2}.
\end{equation}
\end{theorem}

\begin{proof}
\emph{Step 1: Finite-dimensional backward equations.}
Use $A$, $(e_k)$ and $P_N$ from \eqref{eq:Stokes-def}--\eqref{eq:Stokes-eigen}.
The Galerkin equations are
\begin{align}
(p^N(t),\varphi)&+\nu\int_t^T(\nabla p^N,\nabla\varphi)\,ds
+\int_t^T\langle\mathcal B_{\bar y}^*p^N,\varphi\rangle\,ds\nonumber\\
&=\int_t^T(\ell+C_s^*q^N,\varphi)\,ds
-\int_t^T(q^N\,dW_s,\varphi),\qquad\varphi\in V_N,
\label{eq:adj-gal}
\end{align}
with $p^N(T)=0$ and $q^N\in\mathcal L_2(\mathsf U;V_N)$.
Truncate the random convection coefficients and their accumulated energy before
solving this system. For fixed truncation levels its coefficients have
deterministic Lipschitz bounds. Picard iteration and the martingale representation
property of the filtration give a unique solution; see
\cite{HuPeng1991,LuZhang2014,DaPratoZabczyk2014}.
In coordinates the unknown $p^N$ has $N$ components, while $q^N$ is an
$N$-row square-summable array indexed by the Brownian coordinates $j\ge1$.
Thus,  the cylindrical noise is compatible with a finite-dimensional state equation.
No reduction to an $N$-dimensional Wiener process is presumed.

\emph{Step 2: Weighted energy estimate.}
The backward differential is
\[
dp^N=(\nu Ap^N+P_N\mathcal B_{\bar y}^*p^N-P_N\ell-P_NC_t^*q^N)\,dt
+q^N\,dW.
\]
The scalar It\^{o} formula, summed over the $N$ coefficients and integrated from
$t$ to $T$, gives
\begin{align}
\|p^N(t)\|^2&+2\nu\int_t^T\|p^N\|_V^2\,ds
+\int_t^T\|q^N\|_{\mathcal L_2}^2\,ds\nonumber\\
&=2\int_t^T(\ell,p^N)\,ds+2\int_t^T(C_s^*q^N,p^N)\,ds
-2\int_t^T b(p^N,\bar y,p^N)\,ds
-2\int_t^T(p^N,q^N\,dW_s).
\label{eq:ito-adj}
\end{align}
The convection term on the right has a minus sign.
The estimates used to control it and the diffusion derivative are
\begin{align}
2|b(p^N,\bar y,p^N)|&\le\frac\nu2\|p^N\|_V^2+
C_\nu\|\bar y\|_{H^1}^2\|p^N\|^2,\label{eq:conv-bound}\\
2|(C_s^*q^N,p^N)|&\le\tfrac12\|q^N\|_{\mathcal L_2}^2+2K^2\|p^N\|^2,\label{eq:DGq-bound}\\
2|(\ell,p^N)|&\le\|\ell\|^2+\|p^N\|^2.\label{eq:ell-bound}
\end{align}
Use It\^{o}'s formula for $e^{R_1}\|p^N\|^2$. The derivative of the weight places
$R_1'e^{R_1}\|p^N\|^2$ on the left of the backward energy identity.
Taking $k_1$ large enough absorbs the last terms in
\eqref{eq:conv-bound}--\eqref{eq:ell-bound}, leaving half of the weighted
$R_1'\|p^N\|^2$ term. First take expectations at a fixed $t$; the result bounds
the weighted $V$ and $q$ integrals by $C\mathbb E\int_0^T e^{R_1}\|\ell\|^2$.
Then take the supremum. BDG inequality gives
\[
\mathbb E\sup_{t\le T}\left|\int_t^T e^{R_1}(p^N,q^N\,dW)\right|
\le\tfrac14\mathbb E\sup_{t\le T}e^{R_1}\|p^N\|^2
+C\mathbb E\int_0^T e^{R_1}\|q^N\|_{\mathcal L_2}^2\,dt.
\]
The last integral is controlled by the preceding fixed-time estimate; it is
not absorbed with an arbitrary BDG constant. Consequently, the expression on
the left of \eqref{eq:adj-weighted}, for $(p^N,q^N)$, is bounded by
\begin{equation}\label{eq:adj-unif}
C\mathbb E\int_0^T e^{R_1(t)}\|\ell(t)\|^2\,dt.
\end{equation}
For bounded truncations this argument uses bounded weights. Keep the
deterministic baseline $k_1t$ in every truncated weight; truncate only the
convection-dependent integral, cutting off the convection at the same level.
Thus, the bounded diffusion derivative remains controlled after that cutoff.
The displayed estimates are independent of the cutoffs and pass to the full
weight by lower semicontinuity.

The right side of \eqref{eq:adj-unif} is finite because
\[
\mathbb E\int_0^T e^{R_1}\|\ell\|^2\,dt
\le(\mathbb Ee^{2R_1(T)})^{1/2}
\left(\mathbb E\left[\int_0^T\|\ell\|^2\,dt\right]^2\right)^{1/2},
\]
and Theorem~\ref{thm:exp-int} controls the exponential factor.

\emph{Step 3: Existence and uniqueness.}
Extract weak limits in the weighted $V$ and Hilbert--Schmidt spaces, first with
bounded coefficient cutoffs. Every term is linear, and the stochastic integral
preserves weak convergence as a bounded linear map. Localization of the random
coefficient integrals then removes the cutoffs and yields \eqref{eq:adj-var}.
The variational It\^{o} theorem supplies $p\in C([0,T];H)$, the terminal value
passes in the integrated equation, and the estimates pass by lower
semicontinuity. For two solutions in \eqref{eq:adj-weighted}, apply the same
estimate to their difference with $\ell=0$ to obtain uniqueness. Dropping the
weights in \eqref{eq:adj-unif} and using the preceding H\"older estimate proves
\eqref{eq:adj-est}.
\end{proof}

\subsection{A strong form and boundary traction}
The boundary traction requires spatial regularity beyond the variational energy
class. The next proposition states the additional exponential condition and
proves the regularity, rather than assuming that products of two $H^1$ fields
automatically belong to $L^2$.

\begin{proposition}[Pressure and traction]\label{prop:traction}
Let the hypotheses of Theorem~\ref{thm:adj-wp} hold. There is a constant
$k_2=k_2(\nu,K,\mathcal O)>0$, chosen as in the proof, such that if
\begin{equation}\label{eq:traction-moment}
\mathbb E\exp\left(2k_2\int_0^T(1+\|\bar y(t)\|_{L^4}^4)\,dt\right)<\infty,
\end{equation}
then
\begin{equation}\label{eq:adj-strong-reg}
\begin{split}
p&\in L^2_{\mathcal P}(\Omega;C([0,T];V))\cap
L^2_{\mathcal P}(\Omega;L^2(0,T;D(A))),\\
q&\in L^2_{\mathcal P}(\Omega;L^2(0,T;\mathcal L_2(\mathsf U;V))).
\end{split}
\end{equation}
There is a progressively measurable pressure
$\pi_p\in L^2_{\mathcal P}(\Omega;L^2(0,T;H^1(\mathcal O)))$,
normalized by $\int_{\mathcal O}\pi_p=0$, for which \eqref{eq:adj-strong} holds.
The traction
\begin{equation}\label{eq:traction}
\mathcal T(p,\pi_p)=\sigma(p,\pi_p)n,\qquad
\sigma(p,\pi_p)=-\pi_p I+2\nu D(p),\qquad
D(p)=\tfrac12(\nabla p+(\nabla p)^\top),
\end{equation}
belongs to $L^2_{\mathcal P}(\Omega;L^2(0,T;H^{1/2}(\Gamma)^2))$.
Here $I$ is the $2\times2$ identity matrix and $\sigma$ is the Newtonian Cauchy
stress tensor in the pressure convention of \eqref{eq:adj-strong}.
With $c_2,V_0$ from Section~\ref{sec:expint}, the explicit sufficient condition
\begin{equation}\label{eq:traction-smallness}
k_2c_2V_0<\frac{1}{64}
\end{equation}
implies \eqref{eq:traction-moment} uniformly over admissible controls.
\end{proposition}

\begin{proof}
\emph{Step 1: A correct convection estimate at the $V$ level.}
For $v\in D(A)$, \eqref{eq:Stokes-interp} gives
\begin{equation}\label{eq:Bstar-Hbound}
\|-2D(v)\bar y\|_E
\le C\|\bar y\|_{L^4}\|\nabla v\|_{L^4}
\le C\|\bar y\|_{L^4}\|v\|_V^{1/2}\|Av\|^{1/2}.
\end{equation}
Consequently, by Young's inequality with conjugate powers $4/3$ and $4$,
\begin{equation}\label{eq:Bstar-in-H}
2|(\mathcal B_{\bar y}^*v,Av)|
\le\frac\nu4\|Av\|^2+C_\nu\|\bar y\|_{L^4}^4\|v\|_V^2.
\end{equation}
This estimate is used at the Galerkin level, where $v=p^N\in D(A)$, before
passing to the limit. It does not assert an $H^1\times H^1\to L^2$ bound.
At the $H$ level integration by parts also gives
\[
2|b(v,\bar y,v)|=2|b(v,v,\bar y)|
\le\frac\nu2\|v\|_V^2+C_\nu\|\bar y\|_{L^4}^4\|v\|^2.
\]

\emph{Step 2: Weighted $V$ estimate.}
Set $R_2(t)=k_2\int_0^t(1+\|\bar y\|_{L^4}^4)\,ds$. Repeat the $H$ energy
estimate with this weight, using the last inequality. Then apply It\^{o}'s formula
to $e^{R_2}\|A^{1/2}p^N\|^2$. Its quadratic correction is
$e^{R_2}\|q^N\|_{\mathcal L_2(\mathsf U;V)}^2\,dt$ and its coercive term is
$2\nu e^{R_2}\|Ap^N\|^2\,dt$. In addition to \eqref{eq:Bstar-in-H}, use
\[
2|(\ell,Ap^N)|\le\frac\nu4\|Ap^N\|^2+C_\nu\|\ell\|^2,
\qquad
2|(C_t^*q^N,Ap^N)|\le\frac\nu4\|Ap^N\|^2+C_\nu K^2\|q^N\|_{\mathcal L_2(\mathsf U;H)}^2.
\]
Take $k_2$ large enough to absorb the coefficients in both the $H$ and $V$
estimates, leaving a positive fraction of $R_2'\|p^N\|_V^2$ on the left.
The weighted $H$ estimate already controls the last $q^N$ term. Fixed-time
expectations followed by applying the BDG inequality for the supremum, as in Theorem~\ref{thm:adj-wp}, yield
\begin{align}
\mathbb E\Big[\sup_{t\le T}e^{R_2}\|p^N\|_V^2
+\int_0^T e^{R_2}\big(\|Ap^N\|^2+\|q^N\|_{\mathcal L_2(\mathsf U;V)}^2
+R_2'\|p^N\|_V^2\big)\,dt\Big]
\le C\mathbb E\int_0^T e^{R_2}\|\ell\|^2\,dt.
\label{eq:max-reg}
\end{align}
The right side is finite by \eqref{eq:traction-moment} and the fourth moment of
$\|\ell\|_{L^2E}$. The same bounded-coefficient and bounded-weight truncations
as above justify this calculation, with estimates independent of the cutoffs.
Passing to the limit gives \eqref{eq:adj-strong-reg}. To identify this limit
with the weak adjoint, retain also the $R_1$ estimate along the approximations;
its limit lies in the uniqueness class \eqref{eq:adj-weighted}.

\emph{Step 3: Full drift and pressure.}
Squaring \eqref{eq:Bstar-Hbound} and applying Young's inequality gives
\[
\|-2D(p)\bar y\|_E^2\le C\|Ap\|^2+
C\|\bar y\|_{L^4}^4\|p\|_V^2.
\]
Both terms are integrable by \eqref{eq:max-reg}. Also
$\|C_t^*q\|_E\le K\|q\|_{\mathcal L_2(\mathsf U;H)}$, meaning precisely
$\mathbb E\int_0^T\|C_t^*q\|_E^2\,dt<\infty$.
Define the pressure by the full Helmholtz decomposition
\begin{equation}\label{eq:pressure-reconstruct}
\nabla\pi_p=(I-\mathbb P_H)
\big(\nu\Delta p+2D(p)\bar y+\ell+C_t^*q\big),\qquad
\int_{\mathcal O}\pi_p\,dx=0.
\end{equation}
The right side is an $E$-valued gradient. The bounded Helmholtz decomposition
and Poincar\'e's inequality for the mean-zero pressure give
\[
\|\pi_p\|_{H^1}\le C\big(\|p\|_{H^2}+\|2D(p)\bar y\|_E+
\|\ell\|_E+\|C_t^*q\|_E\big).
\]
See \cite{Galdi2011,Temam2001} for this pressure reconstruction. This proves
the stated space-time integrability and, since the reconstruction is bounded
linear in its argument, progressive measurability. Substitution recovers
\eqref{eq:adj-strong}. Reconstructing only the pressure of the Stokes term would
miss the gradient parts of the convection, tracking and diffusion-adjoint terms.

\emph{Step 4: Trace.}
The definition of the Newtonian stress in \eqref{eq:traction} is standard in
\cite{Galdi2011,Ladyzhenskaya1969}. Since $p\in H^2$ and $\pi_p\in H^1$,
their first derivatives and pressure traces give, by the trace theorem
\cite{McLean2000},
\[
\|\mathcal T(p,\pi_p)\|_{H^{1/2}(\Gamma)^2}
\le C(\|p\|_{H^2}+\|\pi_p\|_{H^1}).
\]
Squaring, integrating and taking expectations proves the traction claim.
Finally \eqref{eq:state-exponents} and \eqref{eq:exp-int-est} imply
\eqref{eq:traction-moment} whenever $2k_2c_2<(16V_0)^{-1}$;
\eqref{eq:traction-smallness} is a convenient strictly stronger sufficient condition.
\end{proof}

\begin{remark}\label{rem:adjoint}
Condition \eqref{eq:traction-moment} is an extra hypothesis for the strong
adjoint and traction formula. The general variational adjoint does not require
it. The sufficient condition \eqref{eq:traction-smallness} restricts the noise
intensity relative to the viscosity, domain and admissible lifting bounds.
Changing $\pi_p$ by a time-dependent random constant changes only the normal
traction by a constant; its pairing with a zero-flux boundary perturbation is
unchanged.
\end{remark}

\section{Duality Identity}\label{sec:duality}

This section links the linearized variation to the backward adjoint. The
lifting argument is related to \cite{ChemetovCipriano2025}, while the boundary
term is the Dirichlet adjoint traction. Its sign follows from the adjoint
convention \eqref{eq:adj-strong}.

Let $\bar y=S(\bar a,\bar b)$, $\ell=\bar y-y_d$, and let $(p,q)$ be the
adjoint from Theorem~\ref{thm:adj-wp}. Take a bounded admissible direction
$h=(\delta a,\delta b)\in\mathcal U_0$, with lifting $\beta=\mathcal D h$,
and let $z=w+\beta$ solve \eqref{eq:lin-formal} with $z_0=0$.
Define the variational boundary functional
\begin{equation}\label{eq:boundary-functional}
\mathfrak B(h):=\mathbb E\int_0^T
\left[\langle F_\beta,p\rangle+(q,C_t\beta)_{\mathcal L_2}+(\ell,\beta)\right]\,dt,
\end{equation}
where $F_\beta$ is the $V'$ functional in \eqref{eq:Fbeta}. This expression
is meaningful with the variational adjoint and does not require a classical
traction.

\begin{theorem}[Duality]\label{thm:duality}
Under the assumptions of Theorems~\ref{thm:lin-wp} and~\ref{thm:adj-wp},
\begin{equation}\label{eq:duality-weak}
\mathbb E\int_0^T(\ell,z)\,dt=\mathfrak B(h).
\end{equation}
If additionally \eqref{eq:traction-moment} holds, then
\begin{equation}\label{eq:duality-goal}
\mathbb E\int_0^T(\bar y-y_d,z)\,dt
=-\mathbb E\int_0^T\int_\Gamma
\mathcal T(p,\pi_p)\cdot(\delta a n+\delta b\tau)\,d\gamma\,dt.
\end{equation}
\end{theorem}

\begin{proof}
\emph{Step 1: The product formula for the homogeneous component.}
The initial and terminal conditions are $w(0)=0$ and $p(T)=0$.
The variational It\^{o} product identity \eqref{eq:Ito-product} gives
\begin{equation}\label{eq:ito-pw}
0=\mathbb E\int_0^T\big[\langle p\text{-drift},w\rangle+
\langle w\text{-drift},p\rangle+(q,C_t(w+\beta))_{\mathcal L_2}\big]\,dt.
\end{equation}
The scalar quadratic covariation is
\begin{equation}\label{eq:cov}
[p,w]^{\mathrm{tr}}_T
=\sum_{j\ge1}\int_0^T(qf_j,C_t(w+\beta)f_j)\,dt
=\int_0^T(q,C_t(w+\beta))_{\mathcal L_2}\,dt.
\end{equation}
The notation describes the trace of coordinate covariations, not an inner
product of formal differentials. The martingale terms in the product formula
have zero expectation. For instance their BDG $L^1$ bounds involve
\[
\mathbb E\left(\int_0^T\|p\|^2\|C_tz\|_{\mathcal L_2}^2\,dt\right)^{1/2}
\le(\mathbb E\sup_t\|p\|^2)^{1/2}
   (\mathbb E\int_0^T\|C_tz\|_{\mathcal L_2}^2\,dt)^{1/2}<\infty,
\]
and similarly with $w,q$. Localization followed by this integrability justifies
taking expectations; it is not an assertion that a local martingale always
has zero mean.

\emph{Step 2: Interior cancellation.}
In $V'$ the drifts are
\[
dp=(\nu Ap+\mathcal B_{\bar y}^*p-\mathbb P_H\ell-\mathbb P_HC_t^*q)\,dt+q\,dW,
\]
\[
dw=(-\nu Aw-\mathcal B_{\bar y}w+F_\beta)\,dt+C_t(w+\beta)\,dW.
\]
The Stokes terms cancel by symmetry and the convection terms by
\eqref{eq:Bstar-def}. The diffusion-adjoint cancellation is exactly
\[
-(C_t^*q,w)+(q,C_t(w+\beta))_{\mathcal L_2}
=(q,C_t\beta)_{\mathcal L_2}.
\]
There remains a lifting-dependent stochastic correction. Thus
\begin{equation}\label{eq:core-duality}
\mathbb E\int_0^T(\ell,w)\,dt
=\mathbb E\int_0^T\left[\langle F_\beta,p\rangle+(q,C_t\beta)_{\mathcal L_2}\right]\,dt.
\end{equation}
Adding $\mathbb E\int(\ell,\beta)$ proves \eqref{eq:duality-weak}.

\emph{Step 3: Time integration with the lifting.}
Assume \eqref{eq:traction-moment}. Then $p$ has an $E$-valued drift
\[
a_p=-\nu\Delta p-2D(p)\bar y+\nabla\pi_p-\ell-C_t^*q
\in L^2_{\mathcal P}(\Omega;L^2(0,T;E)).
\]
Since $\beta\in H^1(0,T;E)$ almost surely, it has finite variation in $E$ and
zero quadratic covariation with $p$. The product formula for $(p,\beta)$, with
$p(T)=\beta(0)=0$, gives
\begin{equation}\label{eq:time-ibp}
\mathbb E\int_0^T-(\partial_t\beta,p)\,dt
=\mathbb E\int_0^T(a_p,\beta)\,dt.
\end{equation}
The stochastic integral has zero expectation by the bounded lifting path norm
and the $L^2$ estimate for $q$. No time derivative $\partial_t p$ is assumed.

\emph{Step 4: Green's formula and the sign of the traction.}
For solenoidal $\beta$ and $p|_\Gamma=0$,
\[
(-2D(p)\bar y,\beta)=b(\bar y,\beta,p)+b(\beta,\bar y,p).
\]
Use this identity, \eqref{eq:time-ibp} and the full $E$ adjoint relation
$(q,C_t\beta)_{\mathcal L_2}=(C_t^*q,\beta)$ in
\eqref{eq:boundary-functional}. The convection, $\ell$ and $C_t^*q$ terms cancel,
leaving
\begin{equation}\label{eq:green1}
\mathfrak B(h)=\mathbb E\int_0^T
\left[(-\nu\Delta p+\nabla\pi_p,\beta)-\nu(\nabla\beta,\nabla p)\right]\,dt.
\end{equation}
Green's formula \cite{McLean2000,Galdi2011} reads
\[
(-\nu\Delta p,\beta)=\nu(\nabla p,\nabla\beta)
-\nu\int_\Gamma\partial_n p\cdot h_\Gamma\,d\gamma,
\qquad
(\nabla\pi_p,\beta)=\int_\Gamma\pi_p h_\Gamma\cdot n\,d\gamma.
\]
The pressure boundary term has a plus sign. Since $p|_\Gamma=0$, its tangential
derivatives vanish on the boundary; $\operatorname{div}p=0$ also gives
$\partial_n p\cdot n=0$. Consequently,
$2D(p)n=\partial_n p$ on $\Gamma$ in the trace sense. Therefore,
\begin{equation}\label{eq:traction-term}
\mathfrak B(h)=-\mathbb E\int_0^T\int_\Gamma
\big(-\pi_p I+2\nu D(p)\big)n\cdot h_\Gamma\,d\gamma\,dt.
\end{equation}
Together with \eqref{eq:duality-weak}, this proves \eqref{eq:duality-goal}.
All products are integrable by \eqref{eq:lift-time}, \eqref{eq:lin-est},
\eqref{eq:adj-est} and \eqref{eq:adj-strong-reg}.
\end{proof}

\section{Main results}\label{sec:optimality}

We derive the first-order necessary condition from the one-sided directional derivatives  and
convexity of $U_{\rm ad}$. The variational form remains available without the
extra traction regularity; the explicit boundary representation uses
\eqref{eq:traction-moment}.

Let $j(a,b)=J(a,b)$ be the reduced functional, with the state determined by
\eqref{eq:state}, and let $(\bar a,\bar b)$ be optimal. For
$h=(a-\bar a,b-\bar b)$, $(a,b)\in U_{\rm ad}$, its one-sided directional derivative along the admissible direction $h$ is
\[
j'(\bar a,\bar b)h:=\lim_{\varepsilon\downarrow0}
\frac{j((\bar a,\bar b)+\varepsilon h)-j(\bar a,\bar b)}{\varepsilon}.
\]
To see the chain rule directly, set $z^\varepsilon=(y^\varepsilon-\bar y)/\varepsilon$.
The tracking quotient equals
\[
\mathbb E\int_0^T(\bar y-y_d,z^\varepsilon)\,dt
+\frac\varepsilon2\mathbb E\int_0^T\|z^\varepsilon\|^2\,dt.
\]
Theorem~\ref{thm:gateaux} gives $z^\varepsilon\to z=S'(\bar a,\bar b)h$ in
$L^2(\Omega\times(0,T);E)$, and the last term tends to zero by the uniform
quotient estimate. Expanding the two control squares similarly gives
\begin{equation}\label{eq:derivative-j}
\begin{split}
j'(\bar a,\bar b)h={}&\mathbb E\int_0^T(\bar y-y_d,z)\,dt\\
&+\mathbb E\int_0^T\int_\Gamma
(\lambda_1\bar a\,\delta a+\lambda_2\bar b\,\delta b)\,d\gamma\,dt.
\end{split}
\end{equation}
By \eqref{eq:duality-weak}, its first term is $\mathfrak B(h)$.
When \eqref{eq:traction-moment} holds, write
\[
\Phi_n=\mathcal T(p,\pi_p)\cdot n,\qquad
\Phi_\tau=\mathcal T(p,\pi_p)\cdot\tau.
\]
The strong duality formula yields
\begin{equation}\label{eq:derivative-components}
j'(\bar a,\bar b)h=
\mathbb E\int_0^T\int_\Gamma
\big[(\lambda_1\bar a-\Phi_n)\delta a+
(\lambda_2\bar b-\Phi_\tau)\delta b\big]\,d\gamma\,dt.
\end{equation}
Thus,  $(\lambda_1\bar a-\Phi_n,\lambda_2\bar b-\Phi_\tau)$ is an $L^2$
representative of the derivative: pairing it with an admissible variation in the Hilbert space
$\mathscr H_\Gamma=L^2_{\mathcal P}(\Omega;L^2(0,T;L^2(\Gamma)^2))$
gives the derivative. This statement does not claim that the state map is
defined and differentiable for every $L^2$ boundary input. On the zero-flux
subspace, representatives differing by a spatially constant normal component
define the same functional.

\begin{theorem}[First order optimality condition]\label{thm:optimality}
Under the standing assumptions, \eqref{eq:G-decay} and
\eqref{eq:DG-bound}--\eqref{eq:DG-lip}, every optimal control satisfies
\begin{equation}\label{eq:VI-weak}
\mathfrak B(a-\bar a,b-\bar b)+
\mathbb E\int_0^T\int_\Gamma
\big[\lambda_1\bar a(a-\bar a)+\lambda_2\bar b(b-\bar b)\big]\,d\gamma\,dt
\ge0,\qquad(a,b)\in U_{\rm ad}.
\end{equation}
If additionally \eqref{eq:traction-moment} holds, this becomes
\begin{equation}\label{eq:VI}
\begin{split}
\mathbb E\int_0^T\int_\Gamma
\big[(\lambda_1\bar a-\Phi_n)(a-\bar a)
+(\lambda_2\bar b-\Phi_\tau)(b-\bar b)\big]\,d\gamma\,dt\ge0, \quad (a,b)\in U_{\rm ad}.
\end{split}
\end{equation}
In particular \eqref{eq:traction-smallness} is a sufficient noise-intensity
condition for this boundary form. The conditions are necessary; sufficiency
is not asserted for the nonlinear reduced cost.
\end{theorem}

\begin{proof}
Convexity gives $(\bar a,\bar b)+\varepsilon(a-\bar a,b-\bar b)\in U_{\rm ad}$
for $0\le\varepsilon\le1$. Its cost is at least $j(\bar a,\bar b)$.
Divide this inequality by $\varepsilon>0$, let $\varepsilon\downarrow0$, and
use \eqref{eq:derivative-j}. Formula \eqref{eq:duality-weak} gives
\eqref{eq:VI-weak}; under the additional regularity,
\eqref{eq:derivative-components} gives \eqref{eq:VI}.
\end{proof}

For projection formulas it is essential to keep all constraints. Equip
$\mathscr H_\Gamma$ with the equivalent weighted inner product
\[
(g,h)_\lambda=\mathbb E\int_0^T\int_\Gamma
(\lambda_1 a h_1+\lambda_2 b h_2)\,d\gamma\,dt,
\qquad g=(a,b),\quad h=(h_1,h_2).
\]
Since $U_{\rm ad}$ is compact in $\mathcal U$ and the inclusion
$\mathcal U\hookrightarrow\mathscr H_\Gamma$ is continuous, it is closed and
convex in $\mathscr H_\Gamma$. Its weighted Hilbert projection is well-defined.

\begin{corollary}[Projection characterization]\label{cor:projection}
Under the hypotheses giving \eqref{eq:VI},
\begin{equation}\label{eq:projection-full}
(\bar a,\bar b)=\operatorname{Proj}^{\lambda}_{U_{\rm ad}}
\big(\lambda_1^{-1}\Phi_n,\lambda_2^{-1}\Phi_\tau\big).
\end{equation}
For the larger Hilbert-space set consisting only of the box constraints on
$\Gamma_c$, zero extension and zero total normal flux, assume
$a_{\min}<0<a_{\max}$. Its projection of the same field is
\begin{align}
a_*&=\Pi_{[a_{\min},a_{\max}]}
\left(\frac{\Phi_n-\mu(\omega,t)}{\lambda_1}\right),\label{eq:proj-a}\\
b_*&=\Pi_{[b_{\min},b_{\max}]}
\left(\frac{\Phi_\tau}{\lambda_2}\right)
\quad\text{on }\Gamma_c,\label{eq:proj-b}\\
\int_{\Gamma_c}a_*\,d\gamma&=0,\qquad a_*=b_*=0\quad\text{on }\Gamma\setminus\Gamma_c.
\label{eq:proj-flux}
\end{align}
Here $\Pi_{[m,M]}(r)=\min\{M,\max\{m,r\}\}$ and $\mu$ is a progressively
measurable multiplier determined by \eqref{eq:proj-flux}. These pointwise
formulas describe the actual optimal control if the pair $(a_*,b_*)$ also
belongs to $U_{\rm ad}$. In general the full projection
\eqref{eq:projection-full}, or the variational inequality, is the conclusion.
\end{corollary}

\begin{proof}
The Hilbert projection characterization \cite{Brezis2011} is
$x=\operatorname{Proj}_C^\lambda v$ if and only if
$(x-v,g-x)_\lambda\ge0$ for all $g\in C$. With
$v=(\Phi_n/\lambda_1,\Phi_\tau/\lambda_2)$, this is exactly \eqref{eq:VI}.

For the larger box-and-flux set, fix $(\omega,t)$ and define
\[
F(\mu)=\int_{\Gamma_c}\Pi_{[a_{\min},a_{\max}]}
\left(\frac{\Phi_n(x)-\mu}{\lambda_1}\right)\,d\gamma.
\]
It is continuous and nonincreasing, with limits
$a_{\max}|\Gamma_c|>0$ and $a_{\min}|\Gamma_c|<0$ as $\mu$ tends to
$-\infty$ and $+\infty$. Hence a root exists. A measurable choice, for example
the left endpoint of the zero set, is obtained from rational sublevel tests,
so $\mu$ can be chosen progressively measurable. Different roots, if any,
give the same projected normal control by strict convexity of the quadratic
projection objective.

The scalar projection inequalities give  
\[
(\lambda_1a_*-\Phi_n+\mu)(a-a_*)\ge0,
\qquad
(\lambda_2b_*-\Phi_\tau)(b-b_*)\ge0
\]
for every $a,b$ satisfying the box constraints. Integrating the first inequality over
$\Gamma_c$ removes the multiplier because both normal controls have zero flux.
Integrating in $(\omega,t)$ proves the projection characterization on the
larger set. If this projector belongs to $U_{\rm ad}$, it also minimizes the
projection objective over $U_{\rm ad}$, proving the final assertion.
Otherwise, the additional compact-class, regularity and initial-value constraints
prevent this reduction to independent pointwise clipping.
\end{proof}

If the boxes are absent in that auxiliary projection problem, the flux condition
still remains and the formulas are
\begin{equation}\label{eq:unconstrained}
a_*=\frac{\Phi_n-\langle\Phi_n\rangle_{\Gamma_c}}{\lambda_1},\qquad
b_*=\frac{\Phi_\tau}{\lambda_2},\qquad
\langle\Phi_n\rangle_{\Gamma_c}:=\frac1{|\Gamma_c|}\int_{\Gamma_c}\Phi_n\,d\gamma.
\end{equation}
They apply to the actual control only with the same additional feasibility
requirement. A spatially constant change of the adjoint pressure shifts
$\Phi_n$ and $\mu$ by the same amount, leaving the normal control unchanged.

\section*{Declarations}
\subsection*{Conflict of Interest} Authors declare that there is no conflict of interest regarding the publication of this article.

\subsection*{Funding}
Erkan Nane is supported by A Simons Foundation Collaboration grant for Mathematicians.

\subsection*{Data Availability} 
Data sharing is not applicable to this article.

\bibliographystyle{amsplain}
\bibliography{references}
\end{document}